\documentclass[12pt,oneside, reqno]{amsart}

\usepackage{amssymb}
\usepackage{amsmath,mathdots}
\usepackage{amsfonts}
\usepackage{amsthm}
\usepackage{graphicx}
\usepackage{mathtools,leftindex}
\usepackage{mathrsfs}
\usepackage[mathscr]{eucal}
\usepackage{pict2e}
\usepackage{setspace}
\usepackage{stmaryrd}
\usepackage[normalem]{ulem}

\usepackage{imakeidx}
\makeindex

\usepackage{hyperref}
\usepackage[noabbrev]{cleveref}
\usepackage{xcolor}
\hypersetup{
    colorlinks=true,
    linkcolor=blue,
    filecolor=magenta,      
    urlcolor=cyan,
    citecolor=blue,
}
\usepackage[textwidth=3cm, textsize=small, colorinlistoftodos]{todonotes}
\usepackage{geometry}
\usepackage{multicol}
\usepackage{pdfpages}
\usepackage{cancel}

\usepackage{enumerate}

\input xy
\xyoption{all}
\usepackage[color,matrix,arrow]{xy}
\usepackage{tikz,tikz-cd}
\usetikzlibrary{shapes,arrows}
\usetikzlibrary{arrows.meta}
\usetikzlibrary{bending}
\usetikzlibrary{matrix,arrows,decorations.markings, calc, positioning}
\usetikzlibrary {intersections}
\usetikzlibrary {shapes.geometric}
\usepackage{adjustbox}
\usepackage{todonotes}

\newcommand{\Cat}{\mathcal{C}at}
\newcommand{\colim}{\text{colim}}
\newcommand{\Hom}{\text{Hom}}
\newcommand{\id}{\text{id}}
\newcommand{\diag}{\textbf{diag}}
\newcommand{\fold}{\textbf{fold}}

\newcommand{\tr}{\text{tr}}
\newcommand{\sk}[1]{\text{sk}_{#1}}
\newcommand{\cosk}[1]{\text{cosk}_{#1}}
\newcommand{\ob}{\text{ob}}
\newcommand{\Map}{\text{Map}}
\newcommand{\map}{\text{map}}
\newcommand{\heq}{\text{heq}}
\newcommand{\Ho}{\text{Ho}}
\newcommand{\Mon}{\text{Mon}}
\newcommand{\Alg}{\mathcal Alg}
\newcommand{\C}{\mathcal{C}}
\newcommand{\T}{\mathcal{T}}

\newcommand{\M}{\mathcal{M}}
\newcommand{\Ocal}{\mathcal{O}}
\newcommand{\D}{\mathcal{D}}

\newcommand{\ssets}{\mathcal {SS}ets}
\newcommand{\sets}{\mathcal {S}ets}
\newcommand{\sspaces}{\ssets^{\Delta^{op}}}

\newcommand{\thetanspaces}{\ssets^{\Theta_n^{op}}}
\newcommand{\CSS}{\mathcal{CSS}}
\newcommand{\tm}{\T_{\M}}

\newcommand{\thetasp}[1]{\Theta_{#1} \mathcal{S} p}

\newcommand{\sesp}{\mathcal{S}e {S}p}

\usepackage{multicol}
\usepackage{pdfpages}
\usepackage{cancel}

\theoremstyle{plain}
\newtheorem{theorem}{Theorem}[section]
\newtheorem{lettertheorem}{Theorem}

\newtheorem{proposition}[theorem]{Proposition}

\theoremstyle{definition}

\newtheorem{definition}[theorem]{Definition}
\newtheorem{example}[theorem]{Example}

\makeatletter
\let\c@equation\c@theorem
\numberwithin{equation}{section}
\makeatother

\crefname{corollary}{Corollary}{Corollaries}
\crefname{lemma}{Lemma}{Lemmas}
\crefname{theorem}{Theorem}{Theorems}
\crefname{definition}{Definition}{Definitions}
\crefname{proposition}{Proposition}{Propositions}
\crefname{remark}{Remark}{Remarks}
\crefname{example}{Example}{Examples}

\makeatletter
\newcommand{\adjunction}[4]{%
  #1\colon #2%
  \mathrel{\vcenter{%
    \offinterlineskip\m@th
    \ialign{%
      \hfil$##$\hfil\cr
      \longrightharpoonup\cr
      \noalign{\kern-.3ex}
      \smallbot\cr
      \longleftharpoondown\cr
    }%
  }}%
  #3 \noloc #4%
}
\newcommand{\longrightharpoonup}{\relbar\joinrel\rightharpoonup}
\newcommand{\longleftharpoondown}{\leftharpoondown\joinrel\relbar}
\newcommand\noloc{%
  \nobreak
  \mspace{6mu plus 1mu}
  {:}
  \nonscript\mkern-\thinmuskip
  \mathpunct{}
  \mspace{2mu}
}
\newcommand{\smallbot}{%
  \begingroup\setlength\unitlength{.15em}%
  \begin{picture}(1,1)
  \roundcap
  \polyline(0,0)(1,0)
  \polyline(0.5,0)(0.5,1)
  \end{picture}%
  \endgroup
}
\makeatother

\title{Delooping hypothesis for $(\infty,n)$-categories}
\author{Valentina Zapata Castro}

\begin{document}

\begin{abstract}
In this work we establish a model structure for $(\infty,n)$-categories with a single object using $\Theta_n$-spaces with prescribed Segal and completeness conditions. Then we build a chain of Quillen equivalences between the previously mentioned model and a model of monoidal $(\infty,n-1)$-categories, where we use the category of complete Segal $\Theta_{n-1}$-spaces. The comparison of models extends the categorical principle that monoids correspond to categories with one object, adapting it to the realm of higher categories.
\end{abstract}
\maketitle

\section{Introduction}\label{sec:intro}

When working with mathematical objects, category theory provides a universal language that lets us compare structures across seemingly different fields. One prominent example of a category is the category of topological spaces, whose morphisms are continuous functions between spaces. In this category, the isomorphisms correspond to homeomorphisms between spaces. However, identifying spaces up to homeomorphism can be restrictive and, in various contexts, it is more appropriate to identify spaces that are weakly homotopy equivalent instead. By looking at the homotopy groups of a space, one shifts the perspective and unlocks the possibility of using algebraic machinery to tackle topological problems.

Quillen's work in \cite{HoAlgQuillen} provides axioms for extending classical homotopy theory to a more general setting: model categories. This framework allows us to define the homotopy theory of a model category, where the isomorphisms now capture equivalences up to weak equivalences. This approach naturally extends category theory to the realm of higher category theory, which deals with categories where not only objects and morphisms exist, but also morphisms between morphisms and so on. More specifically, an \emph{$n$-category} is a structure that has $0$-morphisms (objects), $1$-morphisms (morphisms), and $k$-morphisms (morphisms between $(k-1)$-morphisms) for all $k\leq n$, together with axioms defining their relationship akin to the axioms for categories.  By weakening said axioms and imposing equivalence conditions instead of equality, we obtain $(\infty,\infty)$-categories. Furthermore, an \emph{$(\infty,n)$-category} is an $(\infty,\infty)$-category where all $k$-morphisms for $k> n$ are invertible up to homotopy. An alternative way to understand $(\infty,n)$-categories is through enriched categories. For instance, we think of an $(\infty,0)$-category as a topological space, and inductively, an $(\infty,n)$-category as a category enriched in $(\infty,n-1)$-categories. 

In this work, we study $(\infty,n)$-categories through the lens of a specific model, that is, a concrete mathematical framework that encodes the abstract structure of $(\infty,n)$-categories in a precise and workable form. In our particular case, we consider models as the cofibrant-fibrant objects of a model category, which allows us to rigorously define the objects. Furthermore, the models used are such that all objects are cofibrant, so we focus primarily on identifying and analyzing the fibrant objects.

These rich structures of higher categories also admit additional algebraic structures.  For instance, we can additionally consider $(\infty,n)$-categories that have a monoidal structure, that is, a ``multiplication'' map and a ``unit'' object that satisfy strict associativity and unit conditions. If $\C$ is a category, we can define the category of monoids of $\C$, denoted by $\Mon(\C)$. In \cite{SchwedeShipley}, Schwede and Shipley describe a model structure for $\Mon(\C)$ for the particular case when $\C$ is cofibrantly generated, thus giving us an approach that can be used to understand monoidal $(\infty,n)$-categories. Extending the Delooping Hypothesis of Baez and Dolan \cite{Baez1995} to the weak setting, we get that a monoidal $(\infty,n)$-category should correspond to an $(\infty,n+1)$-category with one object. 

In the case when $n=0$, one can model monoidal $(\infty,0)$-categories using the perspective of simplicial monoids, by which we mean simplicial objects in the category of monoids. On the other hand, we can consider reduced Segal categories, which we call Segal monoids, to model $(\infty,1)$-categories with one object. Then it is shown by Bergner in \cite{BergnerSimpMon} that the two model structures are Quillen equivalent.

The main purpose of this work is to prove the tangle hypothesis for $n\geq1$. We describe in detail a sequence of Quillen equivalences that connects the models for monoidal $(\infty,n-1)$-categories and $(\infty,n)$-categories with one object, and the intermediate categories involved. Although there are many equivalent models for $(\infty,n-1)$-categories, we have chosen the model of complete Segal $\Theta_{n-1}$-spaces. In \cite{RezkPresentation} Rezk proves that there is a model structure, denoted by $\Theta_n\CSS$, on the category of $\Theta_n$-spaces where the fibrant objects are complete Segal $\Theta_n$-spaces. One advantage of this model structure is that it is cofibrantly generated, so we can use Schwede and Shipley's approach to obtain a cofibrantly generated model structure that models monoidal $(\infty,n-1)$-categories.

We can also study monoids over a given category using algebraic theories. These theories provide a functorial setting in which we can describe particular algebraic objects. One particular example is the theory of monoids $\T_\M$, which we describe in detail in \Cref{sec:monoids}. Then we can consider strict $\T_\M$-algebras over $\C$, which are product preserving functors $\T_\M\to\C$, to study monoids in $\C$. Using the model of complete Segal $\Theta_{n-1}$-spaces, we have the following result as a particular case of \cref{prop:monoidal-CSS-as-algebras}.
\begin{lettertheorem}\label{thm:A}
    There is a cofibrantly generated model structure on $\Mon(\Theta_{n-1}\CSS)$ that is Quillen equivalent to the model of strict $\T_\M$-algebras over $\Theta_{n-1}\CSS$.
\end{lettertheorem}

Another advantage of using complete Segal $\Theta_n$-spaces is they let us study $(\infty,n)$-categories as seen in  \cite{RezkPresentation}. After modifying the objects of this category so that the $(\infty,n)$-category only has one object, we obtain the following result which is stated in \Cref{sec:FixedObjects} as \cref{prop:Segal-theta2-monoids}.

\begin{lettertheorem}\label{thm:B}
    There is a model structure, denoted by $\Theta_n\mathcal{S}e\mathcal{C}at^{0}_{*}$, where the fibrant objects are $\Theta_n$-spaces with one object that satisfy $n$ Segal conditions and $n-1$ completeness conditions, also called Segal $\Theta_n$-monoids.
\end{lettertheorem}

To build the chain of Quillen equivalences between the model structures mentioned in Theorem \ref{thm:A} and in Theorem \ref{thm:B}, we consider some intermediate categories. The first one being the category of homotopy algebras, denoted by $H\Alg_{\Theta_{n-1}\CSS,*}^{\tm}$, with objects $\T_\M$-algebras that preserve the product up to homotopy and send the terminal object of $\T_\M$ to the discrete $\Theta_{n-1}$ space with one object. The second intermediate category is that of Segal category objects over complete Segal spaces. This category has as objects functors of the form $\Delta^{op}\to\Theta_{n-1}\CSS$ that send the terminal object of $\Delta^{op}$ to the discrete $\Theta_{n-1}$-space with one object. We then specify model structures on the previously mentioned categories to build the following a chain of Quillen equivalences where the top arrow represents the corresponding left adjoint
\[
 \Mon(\Theta_{n-1}\CSS) \leftrightarrows\Alg_{\Theta_{n-1}\CSS}^{\tm}\leftrightarrows H\Alg_{\Theta_{n-1}\CSS,*}^{\tm}\rightleftarrows \mathcal{S}e\mathcal{C}at(\Theta_{n}\CSS)_*\leftrightarrows \Theta_n\mathcal{S}e\mathcal{C}at^{0}_*.
\]
\subsection{Outline of the paper} 

In \cref{sec:background} we establish the categories used and recall some fundamental results in model category theory with special focus on $\Theta_n$-spaces. In \cref{sec:ModelCats} we detail the model structures used in the chain of Quillen equivalences. In \cref{sec:FixedObjects} we construct model structures that fix the object set. In \cref{sec:monoids} we detail the comparison of monoidal complete Segal $\Theta_n$-spaces and describe the connection to structures on algebraic theories. Lastly, in \cref{sec:comparison} we prove the equivalence of models with fixed object set.
 
 \subsection{Acknowledgments} The author would like to thank Julie Bergner for suggesting this problem and helpful feedback, as well as Martina Rovelli for her encouragement and beneficial comments. 

 \subsection{AI Declaration} No generative AI tools or LLMs were used to prepare this manuscript. This work is based on the author's thesis work for which generative AI was only used for minor grammatical corrections.

\section{Categorical background}\label{sec:background}
We begin this section by defining the categories that are used in our constructions and setting up our notation. More specifically, we begin by defining the category $\Theta_n$ and its associated functor category; the category of $\Theta_n$-spaces. These categories are central to the development of the model structures and equivalences explored throughout this work. 

\subsection{The \(\Theta\) construction}
Recall that the simplex category $\Delta$ is the full subcategory of the category of categories $\Cat$, whose objects are $[k]=\{0\to1\to\cdots\to k\}$ for $k\geq 0$. We think of $\Delta$ as having objects that represent strings of composable morphisms and want to generalize this notion to that of a full subcategory of the category of $n$-categories, $n\Cat$, that encapsulates the idea of having strings of now higher dimensional morphisms. We can do this by taking iterated categorical wreath products of $\Delta$ as defined in \cite[\textsection 3]{BergerWreath}. We borrow the language used in \cite[3.2]{RezkPresentation} to define said construction as follows.

\begin{definition}\label{def:theta-construction}
Let $\C$ be a small category. The \emph{$\Theta$-construction} of $\C$ is the category $\Theta(\C)$ with objects 
\[[m](c_1,\dots,c_m),\] 
where $[m]$ is an object of $\Delta$ and $c_i$ is an object of $\C$ for $1\leq i\leq m$. 

A morphism $[m](c_1,\dots,c_m)\to [\ell](d_1,\dots,d_\ell)$ in $\Theta(\C)$ is given by a tuple $(\delta,\{f_{ij}\})$, where $\delta\colon [m]\to [\ell]$ is a morphism in $\Delta$ and $f_{ij}\colon c_i\to d_j$ are morphisms in $\C$ indexed by $1\leq i\leq m$ and $1\leq j\leq \ell$ whenever $\delta(i-1)<j\leq\delta(i)$.
\end{definition}

Using the $\Theta$-construction, we define $\Theta_n$ recursively as follows.

\begin{definition}\label{def:theta_n}
Let $\Theta_0$ be the terminal category with one object and no non-identity morphisms.
We define $\Theta_n=:\Theta(\Theta_{n-1})$ for $n\geq1$.
\end{definition}

When $n=1$, we note that this definition corresponds to the simplex category, meaning $\Theta_1=\Delta$. For $n=2$, we have visualizations the objects of $\Theta_2$, which will be helpful to understand results of later sections. By definition, $\Theta_2=\Theta(\Delta)$, which means that the objects of $\Theta_2$ are of the form $[m]([i_1],\dots,[i_m])$ where $m,i_1,\dots,i_m\geq0$. We can first use the fact that $[m]$ is a category with $m+1$ objects and $m$ consecutive arrows and label them using the given $m$-tuple $([i_1],\dots,[i_m])$ to obtain the following diagram.

\[
\begin{tikzcd}    0\ar[r,"\text{[}i_1\text{]}"]&1\ar[r,"\text{[}i_2\text{]}"]&2\ar[r,"\text{[}i_3\text{]}"]&\cdots\ar[r,"\text{[}i_{m-1}\text{]}"]&m-1\ar[r,"\text{[}i_m\text{]}"]&m.
\end{tikzcd}
\]

This visualization is helpful to better understand the morphisms in $\Theta_2$. For example, the diagram below represents a morphism $({\color{blue}\delta},{\color{red}f_{ij}})$ between the objects $[3]([1],[0],[2])$ and $[3]([2],[4],[2])$, where the blue solid arrows represent a specific map $\delta\colon[3]\to[3]$ and the red dashed arrows correspond to the maps $f_{2,1},f_{3,2}$ and $f_{3,3}$ from left to right respectively.

\[
\begin{tikzcd}[column sep=tiny]
    &0\ar[dr,blue]\ar[rr,"\text{[}1\text{]}"]&&1\ar[dl,blue]\ar[rr,"\text{[}0\text{]}"{name=A}]&&2\ar[rr,"\text{[}2\text{]}"{name=C}]\ar[dl,blue]&&3\ar[dr,blue]\\ 
    &&0\ar[rr,"\text{[}2\text{]}"{name=B}]\arrow[from=A, to=B,red, dashed]&&1\ar[rr,"\text{[}4\text{]}"{name=D}]\arrow[from=C, to=D,red, dashed]&&2\ar[rr,"\text{[}2\text{]}"{name=E}]\arrow[from=C, to=E,red, dashed]&&3.
\end{tikzcd}
\]

We can further the visualization by first noting that the labels used for the arrows $[i_k]$ are themselves categories of consecutive arrows. This information can be encoded in our visualization by using 2-dimensional arrows. For example, the object $[3]([1],[0],[2])$ of $\Theta_2$ is visualized as:

\[
\begin{tikzpicture}
    \node (pt0) at (0,0) {0};
    \node (pt1) at (1,0) {1};
    \node (pt2) at (2,0) {2};
    \node (pt3) at (3,0) {3.};

    \draw [->] (pt0) .. controls (0.3,0.4) and (0.7,0.4).. (pt1);
    \draw [->] (pt0) .. controls (0.3,-0.4) and (0.7,-0.4).. (pt1);
    \draw[->] (pt1)--(pt2);
    \draw [->] (pt2) .. controls (2.3,0.7) and (2.7,0.7).. (pt3);
    \draw[->] (pt2)--(pt3);
    \draw [->] (pt2) .. controls (2.3,-0.7) and (2.7,-0.7).. (pt3);

    \node (A) at (0.5,0.3) {};
    \node (B) at (0.5,-0.3) {};
    \draw[double, -{Classical TikZ Rightarrow[length=1mm]}] (A)--(B);

    \node (C) at (2.5,0.6) {};
    \node (D) at (2.5, 0) {};
    \node (E) at (2.5,-0.6) {};
    \draw[double, -{Classical TikZ Rightarrow[length=1mm]}] (C)--(D);
    \draw[double, -{Classical TikZ Rightarrow[length=1mm]}] (D)--(E);
\end{tikzpicture}
\]

This visualization is particularly helpful as it lets us see the object $[3]([1],[0],[3])$ as a $2$-category with four objects, six generating $1$-morphisms, and three generating $2$-morphisms. With this point of view in mind, we consider the free-standing 0-cell $[0]$, the free-standing 1-cell $[1]([0])$, and the free-standing 2-cell $[1]([1])$. In general we can define the free-standing cells in $\Theta_n$ as follows. Let $0\leq k \leq n-1$ and $c$ be an object of $\Theta_{n-k}$. Define
\[
[1]^{(k)}(c)=\begin{cases}
    \underbrace{[1]([1](\dots[1]}_{k\text{-times}}(c)\dots)),&\text{when } 1\leq k\leq n-1,\\
    c,&\text{when } k=0.
\end{cases}
\]
Then the \emph{free-standing $k$-th cell}, for $0\leq k\leq n-1$, is given by $[1]^{(k)}([0])$, and the $n$-th free-standing cell is given by $[1]^{(n-1)}([1])$. These objects are visualized as follows:
\usetikzlibrary{nfold}
\[
\begin{tikzpicture}
    \node (pt) at (-1.5,0) {0};
    
    \node (pt0a) at (0,0) {0};
    \node (pt1a) at (1,0) {1};

    \node (pt0b) at (2.5,0) {0};
    \node (pt1b) at (3.5,0) {1};

    \node (pt0c) at (5,0) {0};
    \node (pt1c) at (6.5,0){1};

    \node (dots) at (7.5,0){$\cdots$};

    \draw[->] (pt0a)--(pt1a);

    \draw[->] (pt0b).. controls (2.8,0.4) and (3.2,0.4)..(pt1b);
    \draw[->] (pt0b).. controls (2.8,-0.4) and (3.2,-0.4)..(pt1b);

    \draw[->] (pt0c).. controls (5.3,0.55) and (6.2,0.55)..(pt1c);
    \draw[->] (pt0c).. controls (5.3,-0.55) and (6.2,-0.55)..(pt1c);

    \node (A) at (3,0.3) {};
    \node (B) at (3,-0.3) {};
    \draw[double, -{Classical TikZ Rightarrow[length=1mm]}] (A)--(B);
    \node (A1) at (5.4,0.4){};
    \node (A2) at (6.1,0.4){};
    \node (B1) at (5.4,-0.4){};
    \node (B2) at (6.1,-0.4){};
    \draw[double, -{Classical TikZ Rightarrow[length=1mm]}] (A1)--(B1);
    \draw[double, -{Classical TikZ Rightarrow[length=1mm]}] (A2)--(B2);

    \draw[double equal sign distance, nfold=3,
arrows=-Implies] (5.55,0) -- (5.95,0);

\end{tikzpicture}
\]
Recall the face maps $d_0,d_1\colon[0]\to[1]$ from $\Delta$. We can see them as maps between $[0]$ and $[1]([0])$ in $\Theta_2$. We use this same notation for the maps $[1]^{(k)}([0])\to[1]^{(k+1)}([0])$ that are given by the identity in the first $k$ components and $d_i$ in the last one. For example, in $\Theta_3$ we have the maps $d_i\colon[1]([0])\to[1]^{(2)}([0])$ the free-standing 1-cell and the free-standing 2-cell as follows.
\[
\begin{tikzcd}[column sep=small]
0\ar[d,blue]\ar[rr,"\text{[}0\text{]}"{name=A}]&&1\ar[d,blue]\\
    0\ar[rr,"\text{[}1\text{]}(\text{[}0\text{]})"{name=B}]&&1\arrow[from=A, to=B,red, dashed,"d_0"']
\end{tikzcd}\qquad\qquad
\begin{tikzcd}[column sep=small]
0\ar[d,blue]\ar[rr,"\text{[}0\text{]}"{name=A}]&&1\ar[d,blue]\\
    0\ar[rr,"\text{[}1\text{]}(\text{[}0\text{]})"{name=B}]&&1\arrow[from=A, to=B,red, dashed,"d_1"']
\end{tikzcd}
\]

We then think of $\Theta_n$ as a full subcategory of $n\Cat$, the category of all $n$-categories, whose objects represent strings of composable morphisms in $n\Cat$. When we consider functors from $\Theta_n$ to the category $\sets$, we obtain $\Theta_n$-sets. Note that when $n=1$, we obtain simplicial sets, which we denote by $\ssets$. Below we recall some simplicial sets that are used in the constructions of later sections.

\begin{example}\label{ex:m-simplices}
Consider the following simplicial sets.
\begin{enumerate}
    \item The \emph{$m$-simplex}, denoted by $\Delta[m]$, for $m\geq0$, is the simplicial set given by the representable functor $\Hom_{\Delta}(-,[m])$. We call \emph{$n$-cells} the elements of the $n$-level set $\Hom_{\Delta}([n],[m])$.
    \item The \emph{boundary} of the $m$-simplex, denoted by $\partial\Delta[m]$, is the simplicial set given by removing the only non-degenerate $m$-cell, which corresponds to the identity map $\id_{[m]}\in\Hom_{\Delta}([m],[m])$, along with its degeneracies.
    \item The \emph{$k$-horn}, denoted by $\Lambda[m,k]$ for $0\leq k\leq m$, is the simplicial set obtained from removing the $k$-th face, meaning the injective map $[m-1]\to[m]$ that skips the value $k$ in the image, from the boundary $\partial\Delta[m]$.
\end{enumerate}
\end{example}

We have representable objects in $\Theta_n$-sets analogous to the ones above. In order to mention them, we first need the following definition.

\begin{definition}\label{def:degree}
    The \emph{degree} of an object $[m](c_1,\dots,c_m)$ of $\Theta_n$ is given by
    \[
    \deg([m](c_1,\dots,c_m))=m+\sum_{i=1}^m\deg(c_i).
    \]
\end{definition}

\begin{example}\label{ex:theta-sets}
    Consider the following $\Theta_n$-sets:
    \begin{enumerate}
        \item The \emph{representable object}, denoted by $\Theta[m](c_1,\dots,c_m)$, is the $\Theta_n$-set given by the functor $\Hom_{\Theta_n}(-,[m](c_1,\dots,c_m))$, for $m\geq0$ and $c_1,\dots,c_m$ objects of $\Theta_{n-1}$, 
        \item The \emph{boundary} of the representable object, denoted by $\partial\Theta[m](c_1,\dots,c_m)$, is the $\Theta_n$-set given by considering only maps whose source objects have strictly lower degree than that of $[m](c_1,\dots,c_m)$. 
    \end{enumerate}
\end{example}

\subsection{\(\Theta_n\)-spaces} For the perspective considered in this work, $\Theta_n$-sets are not enough to provide models for $(\infty,n)$-categories. We must upgrade them in the following way.
\begin{definition}\label{def:theta-n-space}
    A \emph{$\Theta_n$-space}, for $n\geq 0$, is a functor $\Theta_n^{op}\to\ssets$. We denote by $\ssets^{\Theta_n^{op}}$ the category with objects $\Theta_n$-spaces and morphisms the natural transformations between them.
\end{definition}

Consider $[m](c_1,\dots,c_m)$ an object of $\Theta_n$ and let $X$ be a $\Theta_n$-space. We write $X_{[m](c_1,\dots,c_m)}$ to denote the image of the object $[m](c_1,\dots,c_m)$ under $X\colon\Theta_n^{op}\to\ssets$. Additionally, for $\Theta_2$, we may also use the visualization for the objects to emphasize a given property. For example, for $[1]([2])$, we may also refer to $X_{[1]([2])}$ using the following diagram: 

\[
X\left(\begin{tikzcd} 
    0
    \arrow[bend left=60]{r}[name=LUU, below]{}
    \arrow{r}[name=LUD]{}
    \arrow[swap]{r}[name=LDU]{}
    \arrow[bend right=60]{r}[name=LDD]{}
    \arrow[Rightarrow,to path=(LUU) -- (LUD)\tikztonodes, shorten=-2pt]{r}
    \arrow[Rightarrow,to path=(LDU) -- (LDD)\tikztonodes, shorten=-2pt]{r}
    & 
    1
  \end{tikzcd}\right).
\]

We use the category of $\Theta_n$-spaces as the underlying category for model structures whose fibrant objects model $(\infty,n)$-categories.

In the case of $n=1$, we obtain the category of simplicial spaces. Note that the objects of consideration for this category can be also thought of as bisimplicial sets, meaning functors $\Delta^{op}\times\Delta^{op}\to\mathcal{S}ets$. The following example describes two different ways in which we can regard a simplicial set as a simplicial space considering the two directions of the bisimplicial set.

\begin{example}\label{ex:inclusion-sset-in-sspace} Let $K$ be a simplicial set. 
    \begin{enumerate}
        \item Consider the functor $\ssets\to\sspaces$, which takes $K$ and sends it to the constant simplicial space with value $K$ at each level and all face and degeneracy maps the identity. We abuse notation here and denote by $K$ the resulting simplicial space.
         \item Consider the functor $\ssets\to\sspaces$ that sends $K$ to the simplicial space $K^t$ defined for $m\geq0$, to be the discrete simplicial set $K_m$.
    \end{enumerate}
\end{example}

The notation from the previous example lets us consider the simplicial sets from \Cref{ex:m-simplices} to consider the simplicial spaces $\Delta[m]^t$, $\partial\Delta[m]^t$ and $\Lambda[m,k]^t$. More generally, we can also consider $\Theta_n$-sets and see them as $\Theta_n$-spaces in the following way.
\begin{example}\label{ex:theta-spaces-from-sets}
Let $X$ be a $\Theta_n$-set. Consider the $\Theta_n$-space, also denoted by $X$, obtained by composing the $\Theta_n$-set with the discrete functor $\sets\to\ssets$ that sends each set $S$ to the constant simplicial set with value $S$ in every level.

When $n=1$, this process gives us $x^t$ from \Cref{ex:inclusion-sset-in-sspace}.
\end{example}

The category of simplicial spaces is cartesian closed \cite[2.1]{RezkPresentation} and enriched over the category of simplicial sets. Similarly, the category of $\Theta_n$-spaces is cartesian closed, which can be seen using the definition below.

\begin{definition}
    Let $X$ and $X'$ be two $\Theta_n$-spaces. Their \emph{function space} $\Map_{\thetanspaces}(X,X')$, or simply $\Map(X,X')$ when the context is clear, is the simplicial set that sends an object $[m]$ of $\Delta$ to the set $\Hom_{\thetanspaces}(X\times\Delta[m],X')$.
\end{definition}

In the above definition, we are thinking of the simplicial space $\Delta[m]$ as a $\Theta_n$-space by precomposing the with the functor $\Theta_n^{op}\to\Delta^{op}$ that sends $[m](c_1,\dots,c_m)$ to $[m]$. Furthermore, for any object $[m](c_i,\dots,c_m)$ of $\Theta_n$, we can use the Yoneda lemma to obtain a natural isomorphism
\[
X_{[m](c_i,\dots,c_m)}\cong\Map(\Theta[m](c_i,\dots,c_m),X).
\]

We can also define skeleta and coskeleta, which are relevant for later sections. Note that there is an inclusion functor $\Theta_0\to\Theta_n$ that sends the unique object of $\Theta_0$ to $[0]$ in $\Theta_n$. This functor allows us to drop some information on the $\Theta_n$-space in order to see it as a $\Theta_0$-space, or equivalently, just a space, as seen in the following definition.

\begin{definition}[{\cite[7.4]{Bergner2024}}]\label{def:truncation}
   The \emph{0-truncation}, denoted by $\tr_0\colon\thetanspaces\to\ssets^{\Theta_{0}^{op}}$, is the functor induced by pre-composition with the inclusion functor $\Theta_{0}\to\Theta_n$.
\end{definition}

Using Kan extensions, Bergner proves in \cite[7.5]{Bergner2024} that the functor $\tr_0$ admits a left adjoint $s_0$ and a right adjoint $c_0$. We recall the following definition, which is a particular case of \cite[7.6]{Bergner2024}. 

\begin{definition}\label{def:(co)skeleta}
    For a $\Theta_n$-space $X$, the \emph{0-skeleton} of $X$ is the $\Theta_n$-space given by the composition $\sk{0}(X):=s_0\circ\tr_0(X)$, and the \emph{0-coskeleton} is given by $\cosk{0}(X):=c_0\circ\tr_0(X)$.
\end{definition}
Then we have the following adjunction.
\begin{proposition}[{\cite[7.7]{Bergner2024}}]\label{prop:sk-adjoint-cosk}
    The 0-skeleton and 0-coskeleton functors define an adjoint pair
    \[
    \sk{0}\colon\thetanspaces\rightleftarrows \thetanspaces\colon \cosk{0}.
    \]
\end{proposition}

Lastly, since we want to describe models for $(\infty,n)$-categories with only one object, we want to consider $\Theta_n$-spaces $X\colon\Theta_n^{op}\to\ssets$ where $X_{[0]}=\{*\}$. In order to do this, we first start by considering the weaker condition of $X_{[0]}$ being a discrete simplicial set. The following definition comes from considering the subset $T=\{[0]\}$ in \cite[8.3]{Bergner2024}.

\begin{definition}\label{def:theta-n-0-Segal-precategory}
    A \emph{$\Theta_n$-$[0]$-Segal precategory} is a $\Theta_n$-space $X$ such that $X_{[0]}$ is discrete. We denote by $\thetanspaces_{[0]}$ the full subcategory of $\thetanspaces$ consisting of all the $\Theta_n$-$[0]$-Segal precategories.
\end{definition}

It is shown in \cite[7.1]{Bergner2024} that the inclusion functor
$\thetanspaces_{[0]}\hookrightarrow\thetanspaces$ admits a left adjoint, which we denote by $(-)_r$. We can then define the \emph{$[0]$-discretization} of a $\Theta_n$-space $X$ to be the functor $X_r\colon\Theta_n^{op}\to\ssets$ given by the image of $X$ under said left adjoint. This new functor is a $\Theta_n$-space where $\left(X_r\right)_{[0]}=\pi_0\left(X_{[0]}\right)$ and for $\alpha\neq[0]$, $\left(X_r\right)_\alpha$ is the quotient space of $X_\alpha$ given by collapsing the image of the unique map induced by $\alpha\to[0]$ in $\Theta_n$.

Now that we have established the categories that are going to be used, we can define the model structures that have been established on said categories.

\section{Some model structures}\label{sec:ModelCats}
Model categories can be thought of as the appropriate setting for generalizing the topological concept of a homotopy for an abstract category. Namely, given a category $\C$, a model structure consists of specifying three classes of maps called \emph{weak equivalences}, \emph{fibrations}, and \emph{cofibrations}, which interact well with each other and, in particular, have factorization properties. For more details see \cite[7.1.3]{Hirschhorn}.

A \emph{fibrant} object is one such that the map to the terminal object is a fibration. Using the factorization properties, for any object $x$ of a model category $\C$, we can factor the map from $x$ to the terminal object as an acyclic cofibration, meaning a cofibration that is also a weak equivalence, followed by a fibration. This process lets us find a fibrant object that is weak equivalent to $x$, which we call its \emph{fibrant replacement}. Dually, when the map from the initial object to any object is a cofibration, we call said object \emph{cofibrant}, and for any object $x$ we can find a \emph{cofibrant replacement} by factoring the map from the initial object as a cofibration followed by an acyclic fibration. Fibrant and cofibrant replacements are often useful objects for computations as they have desired properties while remaining close enough to the original object to be considered approximations. In this work we consider model structures where the fibrant objects model the behavior of $(\infty,n)$-categories.

Given two model categories, we can compare whether they encapsulate the same information. The appropriate notion for this comparison is that of a \emph{Quillen equivalence}, see \cite[8.5.20]{Hirschhorn}. When we have a Quillen equivalence between two model categories, their homotopy category is equivalent. Therefore, building chains of Quillen equivalences is the appropriate way of comparing model structures, as done in this work.

Many results about model categories require the structures to be sufficiently nice. Some examples include model categories that are cofibrantly generated \cite[11.1.2]{Hirschhorn}, cellular \cite[12.1.1]{Hirschhorn}, proper \cite[13.1.1]{Hirschhorn}, and combinatorial \cite[2.1]{Dugger}. Furthermore, we would like to construct model categories from given ones in a way that preserves some of these nice properties. In order to state a result that helps us with these constructions, we first recall that for a category $\C$ and a set of maps $I$ in $\C$, an \emph{$I$-injective} is a map which has the right lifting property with respect to every map in $I$, and an \emph{$I$-cofibration} is a map with the left lifting property with respect to every $I$-injective. We then have the following recognition theorem.

\begin{theorem}\cite[11.3.1]{Hirschhorn} \label{thm:cof-gen-ms}
Let $\C$ be a category which has all small limits and colimits. Suppose that $\C$ has a class of weak equivalences which satisfies the two-out-of-three property and which is closed under retracts. Let $I$ and $J$ be sets of maps in $\C$ which satisfy the
following conditions.
\begin{enumerate}
\item Both $I$ and $J$ permit the small object argument.

\item Every $J$-cofibration is an $I$-cofibration and a weak equivalence.

\item Every $I$-injective is a $J$-injective and a weak equivalence.

\item One of the following conditions holds:
\begin{enumerate}
\item a map that is an $I$-cofibration and a weak equivalence is a
$J$-cofibration, or

\item a map that is both a $J$-injective and a weak equivalence is
an $I$-injective.
\end{enumerate}
\end{enumerate}
Then there is a cofibrantly generated model category structure on
$\C$ in which $I$ is a set of generating cofibrations and
$J$ is a set of generating acyclic cofibrations.
\end{theorem}

We have established that we can think of $(\infty,n)$-categories as enriched categories. A \emph{simplicial model category} is a category enriched over simplicial sets satisfying additional compatibility axioms as described in \cite[9.1.6]{Hirschhorn}. In this setting, for $x,y$ two objects of $\C$, we can consider their \emph{homotopy mapping space}, denoted by $\Map^h(x,y)$, which corresponds to the simplicial mapping space of cofibrant-fibrant replacements of $x$ and $y$. We can make use of the homotopy mapping spaces to define what it means to be local.

\begin{definition}\cite[3.1.4]{Hirschhorn}\label{def:S-local}
    Let $\C$ be a model category and $S$ a class of maps in $\C$.
    \begin{enumerate}
        \item We say that an object $z$ of $\C$ is \emph{$S$-local} if $z$ is fibrant and, for every map $f\colon a\to b$ in $S$, the induced map
\[
f^*\colon\Map^h(a,z)\to\Map^h(b,z),
\]
is a weak equivalence.
    \item We say that a morphism $g\colon x\to y$ in $\C$ is an \emph{$S$-local equivalence} (or simply an $S$-equivalence) if, for every $S$-local object  $z$, the induced map
\[
g^*\colon\Map^h(y,z)\to\Map^h(x,z),
\]
is a weak equivalence. We denote by $\overline{S}$ the class of all $S$-local equivalences in $\C$.
    \end{enumerate}
\end{definition}

Having the language from the previous definition lets us recall the following result, which enables the creation of new model structures via localizations on a given model category, so that we can keep track of some of the morphism classes.

\begin{theorem}\cite[4.1.1]{Hirschhorn}\label{thm:bousfield}
Let $\C$ be a cellular model category such that every pushout of a weak equivalence along a cofibration is also a weak equivalence (left proper), and let $S$ be a set of maps in $ \C$. Then there is a model structure, denoted by $L_S\C$ on the underlying category of $\C$ in which:
\begin{enumerate}
        \item the class of weak equivalences of $L_S\C$ equals the class of $S$-local equivalences of $\C$,
        \item the class of cofibrations of $L_S\C$ equals the class of cofibrations of $\C$, and
        \item the fibrant objects of $L_S\C$ are the $S$-local objects of $\C$.
    \end{enumerate}
The model structure $L_S\C$ is left proper cellular and is known as the left Bousfield localization of $\C$ with respect to $S$.
\end{theorem}

If $\C$ is a simplicial model category, then said simplicial structure gives $L_S\C$ the structure of a simplicial model category that is, in particular, cofibrantly generated.

\subsection{Functor categories} Let us recall some important facts and notation that are used throughout this work. Given two categories $\C$ and $\D$, the \emph{functor category}, denoted by $\C^{\D}$, is the category whose objects are functors of the form $\D\to\C$ and whose morphisms are natural transformations between them. When $\C$ is a combinatorial model category and $\D$ is small, there are two important model structures that one can define on the category $\C^{\D}$: the injective and the projective model structures \cite[A.2.8.2]{LurieHigherTopos}. Both of these model structures are such that their weak equivalences are defined objectwise. Furthermore, the injective model structure, denoted by $\C^{\D}_c$, has its cofibrations defined objectwise, while the projective model structure, denoted by $\C^{\D}_f$, has its fibrations defined objectwise. These methods allow us to use the model structure of $\C$ to define a model structure on the functor category.

Most of the categories considered here are such that $\C=\ssets$. For all of the constructions we consider the same underlying model structure on $\ssets$ which is also known as the Quillen model structure. For more details, see \cite[\textsection 2]{HoAlgQuillen}.

An example that is relevant to our constructions in later sections happens when we consider the category of bisimplicial spaces $\ssets^{\Delta^{op}\times\Delta^{op}}$. We know that this category is equivalent to the category of functors of the form $\Delta^{op}\to\ssets^{\Delta^{op}}$. Nevertheless, when we consider the injective model structure on the category of bisimplicial spaces, one might think that this does not correspond to an injective model structure on $(\ssets^{\Delta^{op}})^{\Delta^{op}}$. The following result shows that if $\sspaces$ is also given the injective model structure, the two model categories are Quillen equivalent as well. We present the result in a more general form, where the previous statement is recovered when $n=1$.

\begin{proposition}\label{prop:ExponentLaws}
    The injective model structure of $\left(\thetanspaces\right)^{\Delta^{op}}$, which we denote by $\left(\thetanspaces\right)^{\Delta^{op}}_c$, when $\thetanspaces$ is assumed to also have the injective model structure, is Quillen equivalent to the injective model structure of $\ssets^{\Delta^{op}\times\Theta_n^{op}}$, denoted by $\ssets^{\Delta^{op}\times\Theta_n^{op}}_c$.
\end{proposition}
\begin{proof}
    The result follows from the fact that the weak equivalences and the cofibrations in both cases are defined levelwise, hence the Quillen equivalence is given by the identity functor.
\end{proof}

Lastly, when $\D$ is a Reedy category, see \cite[15.1.2]{Hirschhorn}, we can define the Reedy model structure on $\C^\D$, see \cite[15.3.2]{Hirschhorn}, which has its weak equivalences defined levelwise, as well as explicit descriptions for both fibrations and cofibrations. If $\D$ is also an elegant Reedy category, we have that the injective and Reedy model structures on $\ssets^\D$ coincide \cite{BergnerRezkReedy}. Hence, we obtain a specific description for the cofibrations while also being able to explicitly describe generating sets of cofibrations and acyclic cofibrations. It is shown in \cite[4.5]{BergnerRezkReedy} that $\Theta_n$ is an elegant Reedy category, making $\Theta_n$-spaces a desired context for our work.

\subsection{Segal $\Theta_n$-spaces} We can think of a $\Theta_n$-space $X\colon\Theta_n^{op}\to\ssets$ as having $m$-morphisms given by the image of the free-standing cells $X_{[1]^{(m)}([0])}$. This perspective aligns with the idea that $(\infty,n)$-categories should have $m$-morphisms for higher levels. Nevertheless, we would want to be able to compose morphisms where the source of one of them is the target of the other, but since we have an arbitrary space, composing morphisms is not always possible for a general $\Theta_n$-space. To fix this problem, we impose what are called Segal conditions. 

\begin{definition}\label{def:k-Segal-condition}
    Let $X$ be a $\Theta_n$-space. For $1\leq k\leq n$ we say that $X$ satisfies the \emph{$k$-th directional Segal condition} if the following map
    \[
    X_{[1]^{(k-1)}([m](c_1,\dots,c_m))}\to X_{[1]^{(k)}(c_1)}\times_{X_{[1]^{(k-1)}([0])}}\cdots\times_{X_{[1]^{(k-1)}([0])}}X_{[1]^{(k)}(c_m)},
    \]
    is a weak equivalence of simplicial sets for all $m\geq 2$ and all objects $c_1,\dots,c_m$ of $\Theta_{n-k}$.
\end{definition}
The map in the above definition is induced by the inclusion:
    \[
    \begin{tikzcd}
         \colim\left(\Theta[1]^{(k)}(c_1)\xrightarrow{d_0}\Theta[1]^{(k-1)}([0])\xleftarrow{d_1}\Theta[1]^{(k)}(c_2)\xrightarrow{d_0}\cdots\xleftarrow
         {d_1}\Theta[1]^{(k)}(c_m)\right)\ar[d]\\
         \Theta[1]^{(k-1)}([m](c_1,\dots,c_m)).
    \end{tikzcd}
    \]

Note that if we have a $\Theta_n$-space that satisfies all the directional Segal conditions, then we have that the composition of morphisms is defined up to homotopy. For example, in the case of simplicial spaces we only have the first directional Segal condition that says that the map
\[
X_m\to X_1\times_{X_0}\cdots\times_{X_0}X_1,
\]
is a weak equivalence. When $m=2$, this condition says that the map $X_2\to X_1\times_{X_0}X_1$ given by $(d_2,d_0)$ is a weak equivalence. If we additionally ask that $X$ is Reedy fibrant, we get that the face maps $d_i$ are fibrations so $(d_2,d_0)$ is an acyclic fibration and hence has a homotopy inverse. Composing said homotopy inverse with the face map $d_1\colon X_2\to X_1$ yields the desired composition of morphisms map up to homotopy $X_1\times_{X_0} X_1\to X_1$.

Generally, we can use the visualizations from \Cref{sec:background} to understand the maps described in \cref{def:k-Segal-condition} in terms of $n$-categorical compositions. For example, let $X\colon\Theta_2^{op}\to\ssets$ be Reedy fibrant and satisfying the two directional Segal conditions. For the object $[3]([1],[0],[2])$, the first directional Segal condition can be represented by the following diagram:

\[
X\left(\begin{tikzcd}
    0 \arrow[bend left=40]{r}[name=RrUU, below]{}
     \arrow[bend right=40]{r}[name=RrUD]{}
    \arrow[Rightarrow,to path=(RrUU) -- (RrUD)\tikztonodes, shorten=1pt]{r}
    &[-5pt] 
    1
    \arrow[r,""{name=RUD}]
    &[-10pt] 
    2
    \arrow[bend left=60]{r}[name=LUU, below]{}
    \arrow{r}[name=LUD]{}
    \arrow[swap]{r}[name=LDU]{}
    \arrow[bend right=60]{r}[name=LDD]{}
    \arrow[Rightarrow,to path=(LUU) -- (LUD)\tikztonodes, shorten=-2pt]{r}
    \arrow[Rightarrow,to path=(LDU) -- (LDD)\tikztonodes, shorten=-2pt]{r}
    &[-5pt]  
    3
  \end{tikzcd}\right)\simeq
  X\left(\begin{tikzcd}
    0 \arrow[bend left=40]{r}[name=RrUU, below]{}
     \arrow[bend right=40]{r}[name=RrUD]{}
    \arrow[Rightarrow,to path=(RrUU) -- (RrUD)\tikztonodes, shorten=1pt]{r}
    &[-5pt]  
    1
  \end{tikzcd}\right)\times_{X_0}X\left(\begin{tikzcd}
    0
    \arrow{r}[name=RUD]{}
    &[-10pt] 
    1
    \end{tikzcd}\right)\times_{X_0}X\left(\begin{tikzcd} 
    0
    \arrow[bend left=60]{r}[name=LUU, below]{}
    \arrow{r}[name=LUD]{}
    \arrow[swap]{r}[name=LDU]{}
    \arrow[bend right=60]{r}[name=LDD]{}
    \arrow[Rightarrow,to path=(LUU) -- (LUD)\tikztonodes, shorten=-2pt]{r}
    \arrow[Rightarrow,to path=(LDU) -- (LDD)\tikztonodes, shorten=-2pt]{r}
    &[-5pt]  
    1
  \end{tikzcd}\right).
  \]

Similarly, for the object $[1]([2])$, we can represent the second directional Segal condition by the following diagram:
\[
X\left(\begin{tikzcd} 
    0
    \arrow[bend left=60]{r}[name=LUU, below]{}
    \arrow{r}[name=LUD]{}
    \arrow[swap]{r}[name=LDU]{}
    \arrow[bend right=60]{r}[name=LDD]{}
    \arrow[Rightarrow,to path=(LUU) -- (LUD)\tikztonodes, shorten=-2pt]{r}
    \arrow[Rightarrow,to path=(LDU) -- (LDD)\tikztonodes, shorten=-2pt]{r}
    & 
    1
  \end{tikzcd}\right)\simeq X\left(\begin{tikzcd} 
    0
    \arrow[bend left=60]{r}[name=LUU, below]{}
    \arrow{r}[name=LUD]{}
    \arrow[swap]{r}[name=LDU]{}
    \arrow[Rightarrow,to path=(LUU) -- (LUD)\tikztonodes, shorten=-2pt]{r}
    & 
    1
  \end{tikzcd}\right)X\times_{X_{[1]([0])}}X\left(\begin{tikzcd} 
    0
    \arrow{r}[name=LUD]{}
    \arrow[swap]{r}[name=LDU]{}
    \arrow[bend right=60]{r}[name=LDD]{}
    \arrow[Rightarrow,to path=(LDU) -- (LDD)\tikztonodes, shorten=-2pt]{r}
    & 
    1
  \end{tikzcd}\right).
\]

This representation allows us to understand the first directional Segal condition as decomposing the objects as horizontal compositions of 2-morphisms and the second directional Segal condition as vertical compositions of 2-morphisms. Thus, we can understand the image of any object of $\Theta_n$ as decompositions of the image of the respective free-standing cells.

\begin{definition}[{\cite[5.1]{RezkPresentation}}]\label{def:Segal-theta-n}
    A $\Theta_n$-space $X$ is a Segal $\Theta_n$-space if it is Reedy fibrant and satisfies all the $k$-th directional Segal conditions for $1\leq k\leq n$.
\end{definition}
When $n=1$, we simply call the simplicial space that satisfies the one Segal condition, a Segal space. Now, let us denote by $\thetanspaces_c$ the category of $\Theta_n$-spaces with the Reedy model structure. Then, we can apply left Bousfield localization to $\thetanspaces_c$ to obtain the following model structure. More details about the localizing sets can be found in \cite[\textsection 4]{Bergner2024}.

\begin{theorem}{\cite[8.5]{RezkPresentation}}
    There is a simplicial, combinatorial, cartesian model structure, denoted by $\Theta_n\sesp$, such that
    \begin{enumerate}
        \item[(a)] the cofibrations are the monomorphisms, so that every object is cofibrant, and
        \item[(b)] the fibrant objects are exactly the Segal $\Theta_n$-spaces.
    \end{enumerate}
\end{theorem}

\subsection{Complete Segal $\Theta_n$-spaces} Now that we have composition up to homotopy, we also want to impose additional conditions on the spaces $X_{[1]^{[k]}([0])}$ for a given $\Theta_n$-space. Mainly, if the points of  $X_{[1]^{[k]}([0])}$ represent the $k$-morphisms, we want a suitable notion of equivalences as well as paths for every equivalence between equivalences. We begin by defining the homotopy equivalences. Let us denote by $\ob(X):=\left(X_{[0]}\right)_{0}$. For a fixed $x,y\in\ob(X)$, we define the \emph{mapping object} between $x$ and $y$ to be the pullback
\[
\begin{tikzcd}
                 \map_X(x,y)\arrow[dr, phantom, "\lrcorner", very near start  ]\arrow[r] \arrow[d] & X_{[1](c)} \arrow[d,"{(d_1,d_0)}"] \\
                \left\{(x,y)\right\} \arrow[r] & X_{[0]}\times X_{[0]} ,
            \end{tikzcd}
\]
where the bottom map is the inclusion of the discrete simplicial set $(x,y)$ in $X_{[0]}\times X_{[0]}$ and $c$ is an object of $\Theta_{n-1}$. 

When we restrict to the case when $n=1$, then the mapping object is actually a space. Using this mapping space, we say that two elements $f,g\in(\map_X(x,y))_0$ are \emph{homotopic}, denoted by $f\simeq g$, if they lie in the same connected component of $\map_X(x,y)$.

\begin{definition}\cite[5.5]{RezkHomotopy} \label{def:ho-cat-sesp}\cite[5.2]{BergnerBook}
Let $X$ be a Segal space. We define the \emph{homotopy category} $\Ho(X)$ to be the category with objects $\ob(X)$ and where the morphisms for two $x,y\in \ob(X)$ are given by
        \[
        \Hom_{\Ho(X)}(x,y)=\pi_0(\map_X(x,y)).
        \]
        
We say $f\in\map_X(x,y)$ is a \emph{homotopy equivalence} if $[f]$ is an isomorphism in $\Ho(X)$.
\end{definition}
Let us denote by $X_{\heq}$ the subspace of $ X_1$ of \emph{homotopy equivalences}. For every object $x$ of $X$, we denote by $\id_x$ its \emph{identity map}, which is given by $s_0(x)$. Then, the map $s_0\colon X_0\to X_1$ factors through $X_\heq$, since the identities are homotopy equivalences.

\begin{definition}\cite[\textsection6]{RezkHomotopy}
    A Segal space $X$ is \emph{complete} if the map $s_0\colon X_0\to X_{\heq}$ is a weak equivalence.
\end{definition}

For a $\Theta_n$-space $X$, where $n>1$, we first consider the functor $\tau_\Theta\colon\Delta\to\Theta_n$ that sends $[m]$ to the object $[m]([0],\dots,[0])$ of $\Theta_n$. This functor induces a Quillen pair by \cite[4.1]{RezkPresentation}
\[
(\tau_\Theta)_\#\colon\ssets^{\Delta^{op}}_c\rightleftarrows\thetanspaces_c\colon\tau_\Theta^*.
\]
The image $\tau_\Theta^*(X)$ is called the \emph{underlying simplicial space of $X$}. With this terminology we can define the following homotopy categories.
\begin{definition}{\cite[7.3, 7.4]{RezkPresentation}}\label{def:ho-cat-thetansp}
    Let $X$ be a Segal $\Theta_n$-space. We define its \emph{homotopy category} $\Ho(X)$ to be the category with objects $\ob(X)$ and morphisms for two $x,y\in\ob(X)$ given by
    \[
    \Hom_{\Ho(X)}(x,y)=\Hom_{\Ho(\tau_{\Theta^*}(X))}(x,y).
    \]
    The \emph{enriched homotopy category $\underline{\Ho(X)}$} has object set $\ob(X)$ and mapping object
    \[
    \Map_{\underline{\Ho(X)}}(x,y)=\map_X(x,y)\colon\Theta_{n-1}^{op}\to\ssets.
    \]
\end{definition}
The above definition lets us not only define a subspace of homotopy equivalences in $X_{[1]([0])}$, which we now denote by $\left(X_{[1]([0])}\right)_{\heq}$, but a collection of $n$ subspaces $\left(X_{[1]^{(k)}([0])}\right)_{\heq}$, for $1\leq k\leq n$, of $X_{[1]^{(k)}([0])}$, which can suitably encode the concept of homotopy equivalence for higher morphisms.
\begin{definition}\label{def:completeness-k}
    A Segal $\Theta_n$-space $X$ is said to satisfy the $k$-th completeness condition, for $1\leq k<n$, if we have weak homotopy equivalence of spaces
    \[
    X_{[1]^{(k-1)}([0])}\simeq\left(X_{[1]^{(k)}([0])}\right)_\heq.
    \]
    The $n$-th completeness condition says that there is a weak homotopy equivalence of spaces
    \[
    X_{[1]^{(n-1)}([0])}\simeq\left(X_{[1]^{(n-1)}([1])}\right)_\heq.
    \]
    We call $X$ a complete Segal $\Theta_n$-space if it satisfies all the $k$-th completeness conditions for all $1\leq k\leq n$.
\end{definition}
For the case when $n=1$, being complete is equivalent to being local with respect to the map $E^t\to\Delta[0]^t$, where $E$ is the simplicial set given by the nerve of the walking isomorphism category. That is, the category with two objects and a single isomorphism between them.

Once more, we can apply left Bousfield localization to the model structure $\Theta_n\sesp$ with respect to a suitable class of morphisms to obtain the following model structure.

\begin{theorem}\cite[8.1]{RezkPresentation}\label{thm:ms-CSS}
    There is a simplicial, left proper, combinatorial, cartesian model structure, denoted by $\Theta_n\CSS$, where the fibrant objects are complete Segal $\Theta_n$-spaces. In this model structure, the cofibrations are the monomorphisms, so that every object is cofibrant.
\end{theorem}

In the case when $n=1$, we denote the model structure $\CSS$.

\subsection{Segal objects in $\Theta_n\CSS$}
Lastly, we want to define Segal category objects in complete Segal $\Theta_n$-spaces, as this construction is needed in our chain of Quillen equivalences. This model category can be thought of as a generalization for the Segal categories described in \cite{Bergner3models}.

Segal objects in complete Segal $\Theta_n$-spaces live in the category $\Theta_n\CSS^{\Delta^{op}}$, where the notation emphasizes the model structure considered on the target functor category. Note that this category has as objects functors of the form $\Delta^{op}\to\ssets^{\Theta_n^{op}}$ and since we established in \cref{prop:ExponentLaws} that they are the same as functors $\Delta^{op}\times\Theta_n^{op}\to\ssets$, we refer to them interchangeably.

\begin{definition}\cite[5.1]{Bergner2024}\label{def:Segal-object} 
A \emph{Segal object in $\Theta_n\CSS$} is a Reedy fibrant functor $W\colon\Delta^{op}\to\thetanspaces$ such that, for every $k\geq 2$, the Segal map
\[
W_k\to\underbrace{ W_1\times_{W_0}\cdots\times_{W_0}W_1}_{k \text{ times}},
\]
is a weak equivalence in $\Theta_n\CSS$. 
\end{definition}
Just like in the case of Segal $ \Theta_n$-spaces, for a functor $W\colon\Delta^{op}\to\ssets^{\Theta_n^{op}}$ we can consider its object set to be $\ob(W)=\left(W_0([0])\right)_0$ and for $x,y\in \ob(W)$, we can define the \emph{mapping object}, denoted by $\map_W(x,y)$, as the pullback
\[
\begin{tikzcd}
    \map_W(x,y)\ar[r]\arrow[dr, phantom, "\lrcorner", very near start  ]\ar[d]&W_1\ar[d]\\
    \{(x,y)\}\ar[r]&W_0\times W_0.
\end{tikzcd}
\]
Using Bousfield localizations, we get the following result.
\begin{theorem}{\cite[5.2]{BergnerRezkComparisonII}}
    There is a model structure, denoted by $SeCat(\Theta_n\CSS)$ on the category of functors $\Delta^{op}\times\Theta_n^{op}\to\ssets$ in which the fibrant objects are the Segal objects.
\end{theorem}

\section{Fixed object sets}\label{sec:FixedObjects}
Now that we have recalled the model structures needed in this work, we can add discreteness conditions. Namely, we want to add the condition of having a fixed object set.  First, we consider fixed object set models using $\Theta_n$-spaces and Segal category objects in $\Theta_{n-1}\CSS$. While both perspectives could be useful to describe models for $(\infty,n)$-categories with one object, the former gives us the model for Segal $\Theta_n$-monoids while the latter is used to prove the chain of Quillen equivalences with monoidal complete Segal spaces.

\subsection{Fixed object \(\Theta_n\)-spaces}
Let $\Ocal$ be a given set. We denote by $\thetanspaces_{\Ocal}$ the full subcategory of $\thetanspaces_{[0]}$, from \cref{def:theta-n-0-Segal-precategory}, whose objects have $\Ocal$ as the image of the element $[0]$, thought of as a discrete simplicial set. The morphisms of $\thetanspaces_{\Ocal}$ are maps between $\Theta_n$-spaces that are the identity map on $\Ocal$.

Similar to the strategy of \cite{BergnerSimpMon}, in order to give $\thetanspaces_{\Ocal}$ a model structure, we first need to prove that it has all small limits and colimits. Starting with limits, we motivate the general strategy by looking at the following example.

\begin{example}\label{ex:lim0}
    Consider $\{*\quad*\}$ the category with two objects and no non-identity morphisms. A diagram in $\{*\quad*\}$ consists of two functors $X, Y\colon \Theta_n^{op}\to\ssets$. If we impose the additional condition that $X_{[0]}=Y_{[0]}=\Ocal$, the limit over $\{*\quad*\}$ in $\thetanspaces$ is the product $X\times Y$.
    
    Note that $(X\times Y)_{[0]}=\Ocal\times\Ocal$. This shows that the previous product is no longer an object of $\ssets^{\Theta_n^{op}}_{\Ocal}$. If we think of $\Ocal$ as a $\Theta_n$-space that in every level is the discrete simplicial set $\Ocal$, we can consider the $\Theta_n$-space $\cosk{0}(\Ocal)$ from \cref{def:(co)skeleta}. We also consider the unique $\Theta_n$-space map $\diag\colon\cosk{0}\Ocal\to\cosk{0}(X\times Y)$ which is the diagonal map $\Ocal\to\Ocal\times\Ocal$ in level $[0]$. We then construct the pullback

    \begin{center}
\begin{tikzcd}
    Q\arrow[dr, phantom, "\lrcorner", very near start  ]\arrow[r]\arrow[d]&X\times Y\arrow[d]\\
    \Ocal\arrow{r}{\diag}&\cosk{0}(X\times Y),
\end{tikzcd}
    \end{center}
    where the right vertical map is given by the unit of the adjunction $(\tr_0,c_0)$ from \cref{def:(co)skeleta}. Note that the object $Q$ is an object of $\thetanspaces$ such that $Q_{[0]}=\Ocal$, meaning an object of $\ssets^{\Theta_n^{op}}_{\Ocal}$.
\end{example}
We generalize the method from the previous example to show that the described pullback is the product in $\thetanspaces_\Ocal$. The strategy followed is similar to the proof of \cite[3.5]{BergnerSimpMon} with a correction.
\begin{proposition}\label{prop:smalllims}
    The category $\ssets^{\Theta_n^{op}}_{\Ocal}$ has all small limits.
\end{proposition}

\begin{proof}
Let $\D$ be a small category and let $X_\alpha$ be an object of $\thetanspaces_{\Ocal}$ for all objects $\alpha$ of $\D$. The limit in $\thetanspaces$ has the property that $(\lim_{\D}X_{\alpha})_{[0]}=\Ocal^{\pi_0\D}$. Consider the map determined by the diagonal map in level $[0]$, denoted by $\diag\colon \cosk{0}\Ocal\to \cosk{0}(\lim_{\D}X_{\alpha})$, and define the limit in $\thetanspaces_{\Ocal}$, denoted by $\lim_{\D}^{\Ocal}X_\alpha$, as the pullback
    \begin{center}
\begin{tikzcd}
\lim_{\D}^{\Ocal}X_{\alpha}\arrow[dr, phantom, "\lrcorner", very near start  ]\arrow[r]\arrow[d]&\lim_{\D} X_\alpha\arrow[d]\\
    \cosk{0}\Ocal\arrow{r}{\diag}&
\cosk{0}(\lim_{\D}X_{\alpha}).
\end{tikzcd}
    \end{center}

By construction, $\lim_{\D}^{\Ocal}X_{\alpha}$ is an object of $\thetanspaces_{\Ocal}$, since in level $[0]$, the right vertical map is the identity. To see that the object $\lim_{\D}^{\Ocal}X_{\alpha}$ satisfies the universal property, one can use the universal property of the pullback along with the universal property of $\lim_{\D}X_{\alpha}$ and the fact that $\cosk{0}\Ocal$ should agree with the 0-coskeleton of any other object of $\thetanspaces_{\Ocal}$. Hence we have the desired result.
\end{proof}

A dual process is followed for the case of small colimits.

\begin{proposition}\label{prop:smallcolims}
 The category $\ssets^{\Theta_n^{op}}_{\Ocal}$ has all small colimits.
\end{proposition}
\begin{proof} 

Similarly as with limits, for an indexing category $\D$ we have that $(\colim_{\D}X_\alpha)_{[0]}=\bigsqcup_{\pi_0\D}\Ocal.$ We define the object in $\ssets^{\Theta_n^{op}}_{\Ocal}$, denoted by $\colim_{\D}^{\Ocal}X_\alpha$, as the pushout
     \begin{center}
        \begin{tikzcd}
            \sk{0}(\colim_{\D}X_\alpha)\ar{r}{\fold}\ar{d}&\Ocal\ar{d}\\
            \colim_{\D} X_\alpha\ar{r}&\colim_{\D}^{\Ocal}X_\alpha . \arrow[ul, phantom, "\ulcorner", very near start  ]
        \end{tikzcd}
    \end{center}

Once again, we have that $\colim_{\D} X_\alpha$ is an object of $\thetanspaces_{\Ocal}$ and it has the universal property when we restrict to diagrams in $\ssets^{\Theta_n^{op}}_{\Ocal}$.
\end{proof}

Now that we have constructed a category that is closed under limits and colimits, we want to specify the additional conditions to make it a model category. We begin by considering the injective and projective model structures on $\thetanspaces_{\Ocal}$.

\subsection{Projective model for \(\Theta_n\)-spaces with fixed object set}
Let us find candidates for generating cofibrations and acyclic cofibrations of a projective model structure on $\thetanspaces_{\Ocal}$. Recall that the Quillen model structure $\ssets$ has the following sets for generating cofibrations and acyclic cofibrations, respectively:
   \[
       \begin{array}{l}
         I_{\ssets}=\{\partial \Delta[k]\to\Delta[k]\mid k\geq0\},\\
         J_{\ssets}=\{\Lambda[k,\ell]\to\Delta[k]\mid k>0, 0\leq \ell\leq k\}.
    \end{array}
   \]
   
The projective model structure then is such that a map of $\Theta_n$-spaces $X\to Y$ is an acyclic fibration if and only if for each object $\alpha=[m](c_1,\dots,c_m)$ of $\Theta_n$, the map $X_\alpha\to Y_\alpha$ is an acyclic fibration. More specifically, the map on the level $\alpha$ is characterized by the existence of a lift in any diagram of the form

\[
\begin{tikzcd}
    \partial\Delta[k]\ar[r]\ar[d]&X_\alpha\ar[d]\\
    \Delta[k]\ar[r]\ar[ru, dashed]
    &Y_\alpha,
\end{tikzcd}
\]
for $k\geq0$. Since we have that $X_\alpha\cong\Map(\Theta[\alpha],X)$, we can use the adjunction between products and mapping spaces to see the above diagram equivalently as the diagram:

\[
\begin{tikzcd}
    \partial\Delta[k]\times\Theta[m](c_1,\dots,c_m)\ar[r]\ar[d]&X\ar[d]\\
    \Delta[k]\times\Theta[m](c_1,\dots,c_m)\ar[r]\ar[ru, dashed]
    &Y.
\end{tikzcd}
\]

Note that the above maps are generating cofibrations for the model structure $\thetanspaces_c$, but they are not morphisms in the category $\thetanspaces_{\Ocal}$. To solve this problem, we first modify the objects. Let $\underline{x}=(x_0,\dots,x_m)$ be any $(m+1)$-tuple of elements in $\Ocal$ and consider the $\Theta_n$-space, denoted by $\Theta[m](c_1,\dots,c_m)_{\underline{x}}$, given by the representable object that has the objects $x_i$ as its vertices and has all the other elements of $\Ocal$ that are not in $\underline{x}$ as additional $[0]$-simplices with their respective degeneracies in higher degrees. 

We now consider the maps $\partial\Delta[k]\times\Theta[m](c_1,\dots,c_m)_{\underline{x}}\to \Delta[k]\times\Theta[m](c_1,\dots,c_m)_{\underline{x}}$. Note that after the product with $\partial\Delta[k]$ and $\Delta[k]$, at level $[0]$, we do not have a discrete $\Theta_n$-space. In order to fix this problem, we consider the object $(P_{k,\alpha})_{\underline{x}}$ given by the pushout of the diagram

\begin{center}
    \begin{tikzcd}
\partial\Delta[k]\times\sk{0}\left(\Theta[m](c_1,\dots,c_m)_{\underline{x}}\right)\ar[d]\ar[r]&\sk{0}\left(\Theta[m](c_1,\dots,c_m)_{\underline{x}}\right)\ar[d]\\
\partial\Delta[k]\times\Theta[m](c_1,\dots,c_m)_{\underline{x}}\ar[r]&(P_{k,\alpha})_{\underline{x}},\arrow[ul, phantom, "\ulcorner", very near start  ]
\end{tikzcd}
\end{center}
where the left vertical map is the product of the identity on $\partial\Delta[k]$ and the counit from the adjunction $(s_0,\tr_0)$, and the top horizontal map is the projection map. Note that at level $[0]$, the left vertical arrow in the above diagram coincides with the identity, hence $(P_{k,\alpha})_{\underline{x}}$ is an object of $\thetanspaces_{\Ocal}$.

Similarly, let $(Q_{k,\alpha})_{\underline{x}}$ be the object in $\thetanspaces_{\Ocal}$ given by the pushout of the following diagram:

\begin{center}
    \begin{tikzcd}
\Delta[k]\times\sk{0}\left(\Theta[m](c_1,\dots,c_m)_{\underline{x}}\right)\ar[d]\ar[r]&\sk{0}\left(\Theta[m](c_1,\dots,c_m)_{\underline{x}}\right)\ar[d]\\
\Delta[k]\times\Theta[m](c_1,\dots,c_m)_{\underline{x}}\ar[r]&(Q_{k,\alpha})_{\underline{x}}.\arrow[ul, phantom, "\ulcorner", very near start  ]
\end{tikzcd}
\end{center}

Now that we have two objects in $\thetanspaces_{\Ocal}$, we can consider $(P_{k,\alpha})_{\underline{x}}\to(Q_{k,\alpha})_{\underline{x}}$, which is determined by the map $\partial\Delta[k]\times\Theta[m](c_1,\dots,c_m)_{\underline{x}}\to \Delta[k]\times\Theta[m](c_1,\dots,c_m)_{\underline{x}}$ from the originial lifting diagram. One can see that this new map is the identity of $\Ocal$ in level $[0]$, so it is a morphism of $\thetanspaces_{\Ocal}$. Define $I_f$ to be the set of all maps of the form $(P_{k,\alpha})_{\underline{x}}\to(Q_{k,\alpha})_{\underline{x}}$, where $\alpha$ is an object of $\Theta_n$, $k\geq 0$ and $\underline{x}\in\Ocal^{m+1}\}$. This set is our candidate set for generating cofibrations.

Similarly, we can also define the object $(R_{k,\ell,\alpha})_{\underline{x}}$ as the pushout of the diagram
\begin{center}
    \begin{tikzcd}
\Lambda[k,\ell]\times\sk{0}\left(\Theta[m](c_1,\dots,c_m)_{\underline{x}}\right)\ar[d]\ar[r]&\sk{0}\left(\Theta[m](c_1,\dots,c_m)_{\underline{x}}\right)\ar[d]\\
\Lambda[k,\ell]\times\Theta[m](c_1,\dots,c_m)_{\underline{x}}\ar[r]&(R_{k,\ell,\alpha})_{\underline{x}}.\arrow[ul, phantom, "\ulcorner", very near start  ]
\end{tikzcd}
\end{center}

Define $J_f$ to be the set of all maps of the form $(R_{k,\ell,\alpha})_{\underline{x}}\to(Q_{k,\alpha})_{\underline{x}}$ for $\alpha\in\Theta_n$, $k\geq 1$, $0\leq \ell\leq k$, and $\underline{x}\in\Ocal^{m+1}$. This set is our candidate set of generating acyclic cofibrations.

\begin{proposition}\label{prop:ms-on-theta2spaces-with-O}
There is a cofibrantly generated model structure on $\thetanspaces_{\Ocal}$, denoted by $\thetasp{n}_{\Ocal,f}$, in which the weak equivalences and fibrations are objectwise weak equivalences and fibrations of simplicial sets, respectively.
\end{proposition}
\begin{proof}
We want to use \cref{thm:cof-gen-ms} to prove that the sets $I_f$ and $J_f$ are appropriate generating sets for the model structure of $\thetasp{n}_{\Ocal,f}$. First we note that by Propositions \ref{prop:smalllims} and \ref{prop:smallcolims} we know $\thetanspaces_{\Ocal}$ has all small limits and colimits. We also have that the class of weak equivalences satisfies the two-out-of-three property and is closed under retracts by the fact that their definition is given objectwise. Let us know understand what the $I_f$ and $J_f$-cofibrations are.

A $J_f$-cofibration is a map that has the left lifting property with respect to every $J_f$-injective. Recall that $A\to B$ is $J_f$-injective if it has the right lifting property with respect to every map in $J_f$. In other words, every diagram of the form
    \begin{center}
        \begin{tikzcd}
            (R_{k,\ell,\alpha})_{\underline{x}}\ar[r]\ar[d]&A\ar[d]\\
            (Q_{k,\alpha})_{\underline{x}}\ar[r]\ar[ru, dashed]&B
        \end{tikzcd}
    \end{center}
has a lift. One can see that since the maps in $J_f$ are modifications of the generating acyclic cofibrations in the projective model structure on $\Theta_n$-spaces, the above condition means that the map $A\to B$ is an objectwise fibration of simplicial sets. Therefore $J_f$-injectives are maps that are objectwise fibrations in $\ssets$. Since the model structure of $\thetasp{n}_{\Ocal,f}$ has the property that fibrations are defined objectwise, have that $J_f$-cofibrations are the acyclic cofibrations on $\thetasp{n}_{\Ocal,f}$.

On the other hand, an $I_f$-cofibration is a map that has the left lifting property with respect to the $I_f$-injectives. That is, maps $X\to Y$ such that every diagram of the form
\begin{center}
    \begin{tikzcd}
        (P_{k,\alpha})_{\underline{x}}\ar[r]\ar[d]&X\ar[d]\\
            (Q_{k,\alpha})_{\underline{x}}\ar[r]\ar[ru, dashed]&Y
    \end{tikzcd}
\end{center}
has a lift. One can see that the $I_f$-cofibrations correspond to maps that have the left lifting property with respect to the objectwise acyclic fibrations on $\ssets$, in other words, the cofibrations of $\thetasp{n}_{\Ocal,f}$. Using the above description we have the following.
\begin{enumerate}
    \item The classes of maps $I_f$ and $J_f$ permit the small object argument by the fact that they are modified versions of maps that do.
    \item The $J_f$-cofibrations, which correspond to acyclic cofibrations, are $I_f$-cofibrations that are also weak equivalences.
    \item The $I_f$-injectives, which correspond with acyclic fibrations, are $J_f$-injectives that are also weak equivalences.
    \item A $J_f$-injective, that additionally is a weak equivalence, then it is objectwise an acyclic fibration.
\end{enumerate}
  
Therefore, by \cref{thm:cof-gen-ms}, $I_f$ is a set of generating cofibrations and $J_f$ a set of generating acyclic cofibrations for $\thetasp{n}_{\Ocal,f}$.
\end{proof}

Now that we have a model structure on $\thetanspaces_{\Ocal}$, we want to localize it so that the fibrant objects are Segal $\Theta_n$-spaces with $\Ocal$ at level $[0]$ that satisfy the $k$-th completeness conditions from \cref{def:completeness-k}, for $1<k\leq n$. For $\underline{x}=(x_0,\dots,x_m)$ an ($m+1$)-tuple in $\Ocal$ we define $G[m](c_1,\dots,c_m)_{\underline{x}}$ as the colimit
\[
\colim\left(\Theta[1](c_1)_{(x_0,x_1)}\gets \Theta[0]_{x_1}\to\cdots\gets\Theta[0]_{x_{m-1}}\to\Theta[1](c_m)_{(x_{m-1},x_m)}\right),
\]
which is analogous to the objects used for the Segal conditions in the previous section. We write the inclusion
\[
se^{(c_1,\dots,c_m)}_{\underline{x}}\colon G[m](c_1,\dots,c_m)_{\underline{x}}\to \Theta[m](c_1,\dots,c_m)_{\underline{x}},
\]
and consider the set
\[
Se_{\Theta_n,\Ocal}=\{se^{(c_1,\dots,c_m)}_{\underline{x}}\mid m\geq2,c_1,\dots,c_m\in\ob(\Theta_{n-1}),x_0,\dots,x_m\in\Ocal\}.
\]

In order to use the intertwining functor $V[1](\varphi)$ for our case, we consider modifications analogously to before. Namely, since $V[1](A)$ only has two elements at level $[0]$ for any $\Theta_{n-1}$-space $A$, we modify it for $(x,y)\in\Ocal\times\Ocal$ to obtain $V[1](A)_{(x,y)}$ an object in $\thetanspaces_{\Ocal}$. Modifying appropriately the source and target objects, we obtain that $V[1](\varphi)_{(x,y)}$ is morphism in $\thetanspaces_{\Ocal}$. Therefore, we consider the set
\[
V[1](Se)_{\Ocal}=\{V[1](\varphi)_{(x,y)}\mid (x,y)\in\Ocal^{2}\}.
\]
The following result follows from \cref{thm:bousfield}.
\begin{proposition}
    There is a model category structure, denoted by $\Theta_n\mathcal{S}e\mathcal{S}p_{\Ocal}$,  obtained by localizing $\thetasp{n}_{\Ocal,f}$ with respect to the set of maps $Se_{\Theta_n,\Ocal}\cup V[1](Se)_{\Ocal}$.
\end{proposition}

Note that by construction of our model structure, the fibrant objects are the Segal $\Theta_n$-spaces with $\Ocal$ in level $[0]$. Now the last step for the model structure of Segal $\Theta_n$-monoids consists of adding completeness conditions. Note that in our case, since we have been considering $\Theta_n$-spaces that are discrete at level $[0]$, we can just consider the second and higher completeness conditions. We wan use use the intertwining functor once more to ``push-up'' the completeness condition on simplicial spaces given by localizing with respecto to the map $E^t\to\Delta[0]^t$. We also modify the objects in the same manner as before to obtain a map $V[1](E^t)_{(x,y)}\to V[1](\Delta[0]^t)_{(x,y)}$ so that we obtain a model structure where fibrant objects only satisfy the $k$-th complete conditions for $2\leq k\leq n$.

Consider the set 
\[
Cpt_{\Theta_n,\Ocal}=\{V[1]\left(E^t\to\Delta[0]^t\right)_{(x,y)}\mid (x,y)\in\Ocal^2\}.
\]

\begin{proposition}\label{prop:Segal-theta2-monoids}
        There is a model structure, denoted by $\Theta_n\mathcal{S}e\mathcal{C}at^{0}_{\Ocal,f}$,
          obtained by localizing $\Theta_n\mathcal{S}e\mathcal{S}p_{\Ocal}$ with respect to the set of maps $Cpt_{\Theta_n,\Ocal}$. 
\end{proposition}

\subsection{Injective model for $\Theta_n$-spaces with fixed object set}
Let us now consider a model structure on $\ssets^{\Theta_n^{op}}_{\Ocal}$ obtained by localizing the injective model structure instead. We mentioned before that this model structure coincides with the Reedy model, so the generating sets of cofibrations and acyclic cofibrations can be taken from there. A set of generating cofibrations for the model structure $\ssets^{\Theta^{op}_n}$ is given by the set of maps
\[
\left(\partial\Delta[k]\times\Theta[\alpha]\right)\cup\left(\Delta[k]\times\partial\Theta[\alpha]\right) \to  \Delta[k]\times\Theta[\alpha],
\]
where $k\geq0$ and $\alpha$ is an object of $\Theta_n$ \cite[\textsection 6.1]{BergnerRezkComparisonI}. The above map is given by the inclusion, where the union in the domain is taken over the intersection $\partial\Delta[k]\times\partial\Theta[\alpha]$. To modify these maps, we first reduce the objects using the discretization functor from \Cref{sec:background} to obtain maps
\[
\left(\left(\partial\Delta[k]\times\Theta[\alpha]\right)\cup\left(\Delta[k]\times\partial\Theta[\alpha]\right) \right)_r\to \left(\Delta[k]\times\Theta[\alpha]\right)_r.
\]

Since we want to consider a model structure in $\ssets^{\Theta_n^{op}}_\Ocal$, we modify further the objects as we did for the projective case. Mainly, for an $(m+1)$-tuple $\underline{x}=(x_0,\dots,x_m)$ of elements of $\Ocal$ we consider the $\Theta_n$-spaces $\Theta[m](c_1,\dots,c_m)_{\underline{x}}$ and $\partial\Theta[m](c_1,\dots,c_m)_{\underline{x}}$ which have the elements $x_i$ as its vertices and all the other elements of $\Ocal$ as additional $[0]$-cells. We define the set $I_c$ as contaning all the maps
\[
\left(\left(\partial\Delta[k]\times\Theta[\alpha]_{\underline{x}}\right)\cup\left(\Delta[k]\times\partial\Theta[\alpha]_{\underline{x}}\right)\right)_r \to \left( \Delta[k]\times\Theta[\alpha]_{\underline{x}})\right)_r,
\]
where $\alpha=[m](c_1,\dots,c_m)$, $0\leq k, m$ and $\underline{x}\in\Ocal^{m+1}$. Similarly, we have that a generating set of acyclic cofibrations for $\ssets^{\Theta_n^{op}}$ is given by maps of the form
\[
\left(\Lambda[k,\ell]\times\Theta[\alpha]\right)\cup\left(\Delta[k]\times\partial\Theta[\alpha]\right)\to\Delta[k]\times\Theta[\alpha],
\]
where the union is again taken over the intersection $\Lambda[k,\ell]\times\partial\Theta[\alpha]$, as seen in \cite[\textsection 4]{Bergner2024}. Modifying the objects once more we obtain a set of generating cofibrations $J_c$ as containing all the maps
\[
\left(\left(\Lambda[k,\ell]\times\Theta[\alpha]_{\underline{x}}\right)\cup\left(\Delta[k]\times\partial\Theta[\alpha]_{\underline{x}}\right)\right)_r\to\left(\Delta[k]\times\Theta[\alpha]_{\underline{x}}\right)_r, 
\]
where $\alpha=[m](c_1,\dots,c_m)$, $1\leq k$, $0\leq m$, $0\leq \ell\leq k$, and $\underline{x}\in\Ocal^{m+1}\}.$
\begin{proposition}
    There is a cofibrantly generated model structure on $\ssets^{\Theta_n^{op}}_\Ocal$, denoted by $\Theta_n\mathcal{S}p_{\Ocal,c}$, in which the weak equivalences and cofibrations are objectwise weak equivalences and cofibrations of simplicial sets, respectively.
\end{proposition}
\begin{proof}
    Since the underlying category is the same as the underlying category for the projective case, we know that $\Theta_n\mathcal{S}p_{\Ocal,c}$ has small limits and colimits by \cref{prop:smalllims} and \cref{prop:smallcolims}. Using the same arguments, since the weak equivalences are the same, we also have that they satisfy the two-out-of-three property and are closed under retracts. We also have that the two sets of maps $I_c$ and $J_c$ permit the small object argument. Let us now explore the $I_c$ and $J_c$-cofibrations.
    
    Let $A\to B$ be an $I_c$-injective, that is, $A\to B$ has the right lifting property with respect to every map in $I_c$. Once again, one can see that the maps in $I_c$ are modifications of the generating cofibrations and hence the $I_c$-injectives correspond to the maps of Segal precategories with $\Ocal$ in level $[0]$ which are Reedy acyclic fibrations. Therefore, $I_c$-cofibrations correspond precisely to the objectwise cofibrations of simplicial sets.

    Similarly, $J_c$-injectives are maps of Segal precategories with $\Ocal$ in level $[0]$ that are Reedy fibrations. Hence $J_c$-cofibrations are objectwise acyclic cofibrations. By \cref{thm:cof-gen-ms} we have our desired result.
\end{proof}

We can localize the above model structure with respect to the same class of maps that we used to localize the projective model structure to obtain a model structure $\Theta_n\mathcal{S}e\mathcal{C}at^0_{\Ocal,c}$ where the fibrant objects are Reedy fibrant $\Theta_n$-spaces with $\Ocal$ as the image of $[0]$, that satisfy the $n$ Segal conditions and the $k$ completeness conditions for $2\leq k\leq n$. 

\begin{definition}
    A \emph{Segal $\Theta_n$-monoid} is a fibrant object in the model structure $\Theta_n\mathcal{S}e\mathcal{C}at^0_{\Ocal,c}$ when $\Ocal=\{*\}$.
\end{definition}

The following proposition motivates the fact that we also call Segal $\Theta_n$-monoids the fibrant objects of the projective model structure.

\begin{proposition}\label{thm:inj=proj-Segal-thetan-monoids}
    The identity functor induces a Quillen equivalence of model categories
    \[
    \Theta_n\mathcal{S}e\mathcal{C}at^0_{\Ocal,f}\rightleftarrows \Theta_n\mathcal{S}e\mathcal{C}at^0_{\Ocal,c}.
    \]
\end{proposition}
\begin{proof}
    We know that the cofibrations of $\Theta_n\mathcal{S}e\mathcal{C}at^0_{\Ocal,f}$ are monomorphisms, hence the left adjoint identity functor preserves cofibrations. Furthermore, note that both model structures are left Bousfield localizations of model structures whose weak equivalences are given objectwise. Since the localization is done with respect to the same set of maps, the weak equivalences are the same. Thus, the left adjoint identity functor preserves the acyclic cofibrations and is therefore a Quillen pair.

    Lastly, given that the weak equivalences are the same, the Quillen pair is actually a Quillen equivalence.
\end{proof}

\subsection{Segal category objects in $\Theta_n\CSS$ with fixed object set}
Lastly, we consider adding a discreteness condition to the Segal category objects from \Cref{sec:ModelCats}. In \Cref{sec:comparison}, we compare Segal $\Theta_n$-monoids with Segal category objects in $\Theta_{n-1}\CSS$ with fixed object set, but we recall the constructions for $n$ in what follows.

Let us denote by $\Theta_n\CSS^{\Delta^{op}}_{\Ocal}$ the category of functors $W\colon\Delta^{op}\to\Theta_n\CSS$ that have the additional condition that $W_0$ corresponds to the discrete object in $\Theta_n\CSS$ given by $\Ocal$. The morphisms in $\Theta_n\CSS^{\Delta^{op}}_{\Ocal}$ are functors that in level 0 are the identity of $\Ocal$.

\begin{theorem}\label{thm:SeCatInCSS}\cite[\textsection4.12]{BergnerRezkComparisonI}
    There are two model structures on $\Theta_n\CSS^{\Delta^{op}}_{\Ocal}$ denoted by $\mathcal{S}e\mathcal{C}at(\Theta_n\CSS)_{\Ocal,f}$ and $\mathcal{S}e\mathcal{C}at(\Theta_n\CSS)_{\Ocal,c}$.
\end{theorem}
The two model structures from the previous theorem have been compared in the following result.
\begin{proposition}\cite[7.1]{BergnerRezkComparisonI}\label{prop:sect-inj=proj}
    The identity functor gives a Quillen equivalence
    \[
\mathcal{S}e\mathcal{C}at(\Theta_n\CSS)_{\Ocal,f}\rightleftarrows \mathcal{S}e\mathcal{C}at(\Theta_n\CSS)_{\Ocal,c}.
    \]
\end{proposition}

\section{Monoids as algebraic theories}\label{sec:monoids}
Now that we have established a model structure for Segal $\Theta_n$-monoids, we would like to do the same for monoidal complete Segal spaces. We begin with the general setting. Let $\C$ be a cofibrantly generated monoidal model category and denote by $\Mon(\C)$ the category of monoids in $\C$. Moreover, assume that every object in $\C$ is small relative to the entire category and that $\C$ satisfies the monoid axiom. 

Using the results of \cite[4.1]{SchwedeShipley} in the case when $R$ is the unit of the monoidal product, we have the following result.

\begin{theorem}\label{thm:monC}
    For a model category $\C$ that satisfies the conditions above, there is a cofibrantly generated model structure on the category $\Mon(\C)$, where weak equivalences and fibrations are given by the underlying model structure of $\C$.
\end{theorem}

When $\C$ is the category of complete Segal $\Theta_n$-spaces, this gives us a cofibrantly generated model structure on $\Mon(\Theta_n\CSS)$.

\subsection{Algebras of algebraic theories}
An alternative and yet useful way to think of monoidal categories is in terms of strict algebras over the theory of monoids. For that, let us first recall the concept of algebraic theories.

\begin{definition}
An \emph{algebraic theory} $\T$ is a small category with finite products and objects denoted by $T_i$ for $i\geq0$. For each $i$, $T_i$ is equipped with an isomorphism $T_i\cong(T_1)^{\times i}$. In particular, we have that $T_0$ is the terminal object.
\end{definition}

One particular algebraic theory that we are interested in is the theory of monoids. To define this algebraic theory, let us consider the full subcategory of the category of monoids generated by representatives $T_i$ of the isomorphism classes of free monoids on $i$ generators. Then, we define the theory of monoids, denoted by $\T_\M$, as the opposite of the category described above. Note that $\T_\M$ is an algebraic theory since we have that each $T_i$ is canonically the coproduct of $i$ copies of $T_1$ in the category of monoids, which becomes the product in $\T_\M$.

In order to understand the structure in $\tm$, let us write $t$ as the generator of $T_1$ and $t_1, t_2$ the two generators of $T_2$. Then, we can consider the map in the category of monoids $T_1\to T_2$ that sends $t$ to $t_1t_2$. This map gives us a map $m\colon T_1\times T_1\cong T_2\to T_1$ in $\tm$ that we can consider as our multiplication map. Another collection of maps that is useful in $\T_\M$ is the projection maps $p_{i,j}\colon T_n\to T_1$ for each $1\leq j\leq n$, which are not exclusive to just the theory of monoids. Hence, we can use them for an arbitrary algebraic theory to define $\T$-algebras as follows.

\begin{definition}\cite[3.6]{Alexthesis}
    Given an algebraic theory $\T$ and a category $\C$ with products, a \emph{strict $\T$-algebra} $A$ over a category $\C$ is a product-preserving functor $A\colon \T\to\C$.
\end{definition}

In the above definition, product-preserving means that for each $i\geq0$ the canonical map $A(T_i)\to A(T_1)^i$ induced by the $i$  projection maps $p_{i,j}$, is an isomorphism in $\C$. We also have that $A(T_0)$ is the terminal object in $\C$. We consider the category of all strict $\T$-algebras over $\C$ and denote it by $\Alg^\T_\C$.

In the particular case where $\T$ is the theory of monoids, we note that a $\T_\M$-algebra $A$ defines a monoid structure on the object $A(T_1)$. This monoidal structure can be seen explicitly by defining a monoid operation $\otimes_A$ as the following composition 
\[\begin{tikzcd}
    \otimes_A\colon A(T_1)\times A(T_1)\cong A(T_2)\cong A(T_1\times T_1)\ar[r,"A(m)"]& A(T_1)
\end{tikzcd}.\]
This operation allows us to consider the following equivalence of categories
\[
   F_1\colon \Mon(\C)\longleftrightarrow \Alg_{\C}^{\tm} \colon G_1,
\]
defined for any object $X$ of $\Mon(\C)$ by $F_1(X)\colon \T_\M\to \C$ where $F_1(X)(T_i)=X^{\times i}$ and $F_1(X)(m)$ is the monoid map $X\times X\to X$. Conversely, we have that for an algebra $A\colon \T_\M\to \C$, $G_1(A)$ is the monoid $A(T_1)$ with operation $\otimes_A$.

Consider the evaluation functors for $i\geq 0$
\[
U_i\colon \Alg_{\C}^{\tm}\to\C,
\]
given by $U_i(A)=A(T_n)$. We say a map $f\colon A\to A'$ induces a property in $\C$ if the maps $U_i(f)\colon A(T_i)\to B(T_i)$ satisfy said property in $\C$ for all $i\geq0$.
\begin{theorem}\cite[4.6]{Alexthesis}
    There is a model structure on $\Alg_{\C}^{\tm}$ where the weak equivalences are maps that induce weak equivalences in $\C$, and the fibrations are maps that induce fibrations in $\C$. 
\end{theorem}

We now justify the claim that working with strict algebras is equivalent to working with monoidal objects in any monoidal category $\C$.
\begin{proposition}\label{prop:monoidal-CSS-as-algebras}
    The equivalence of categories mentioned above
    \[
    G_1\colon\Alg_{\C}^{\tm} \rightleftarrows\Mon(\C)\colon  F_1,
    \]
    is a Quillen equivalence between the model structure defined above for $\Alg_{\C}^{\tm}$ and the model structure from \Cref{thm:monC} for $\Mon(\C)$.
\end{proposition}
\begin{proof}
First, let us see that the adjoint pair is a Quillen pair. For that, let $X\to X'$ be a fibration in $\Mon(\C)$ and hence a fibration in $\C$. Now consider the map of algebras $F_1(X\to X')$. Note that the evaluation maps $U_i(F_1(X\to X'))$ correspond to products of the fibration $X\to X'$ and hence are also fibrations in $\C$. Therefore $F_1$ preserves fibrations.

If $X\to X'$ is now an acyclic fibration, we have the added condition that $X\to X'$ is a weak equivalence in $\C$. Then, $F_1(X\to X')$ is an acyclic fibration in $Alg_{\C}^{\tm}$ so $F_1$ preserves acyclic cofibrations.

Now, note that every map $X\to X'$ of monoids in $\C$ is a weak equivalence precisely if $F_1(X)$ is. We also have that if $A$ is a cofibrant object of $Alg_{\C}^{\tm}$, the unit map $A\to F_1G_1(A)$ is a weak equivalence since it is actually an isomorphism. Hence the Quillen pair induces a Quillen equivalence.
\end{proof}

Considering the case when $\C=\Theta_n\CSS$ we have that there is a Quillen equivalence
\[
G_1\colon\Alg_{\Theta_n\CSS}^{\tm}\rightleftarrows\Mon(\Theta_n\CSS)\colon F_1.
\]

\subsection{Homotopy algebras}
In order to construct a chain of Quillen equivalences between $\Alg_{\Theta_{n-1}\CSS}^{\tm}$ and $\thetasp{n}_{*}$, we first need to consider a weaker version of $\T$-algebras.
\begin{definition}\cite[1.2]{Badzioch}
    Given an algebraic theory $\T$ and a model category $\C$, a \emph{homotopy $\T$-algebra over $\C$} is a functor $X\colon \T\to \C$ which preserves products up to homotopy.
\end{definition}

The property of preserving products up to homotopy in the above definition means that for each $i\geq0$, the canonical map $X(T_i)\to X(T_1)^i$ induced by the projection maps $p_{i,j}\colon T_i\to T_j$ for each $1\leq j\leq i$, is a weak equivalence in $\C$. In particular, we assume that $X(T_0)$ is weakly equivalent to the terminal object of $\C$.

Consider the particular case where $\C=\Theta_n\CSS$ and $\T=\tm$. We want to construct a model category structure where the fibrant objects are the homotopy $\tm$-algebras over $\Theta_n\CSS$. Let $\Theta_n\CSS^{\tm}_f$ denote the projective model structure. Consider the set of maps    
\[
P=\{p_i\colon\bigsqcup_{k=1}^i\Hom_{\tm}(T_1,-)\to\Hom_{\tm}(T_i,-) \mid
 i\geq0\}.
\]
We use the above set of maps to localize the model structure of $\Theta_n\CSS^{\tm}_f$. 
\begin{proposition}{\cite[5.6]{BergnerRezkComparisonI}}\label{prop:modelhomotopyalgebras}
    There is a model category structure $H\Alg_{\Theta_n\CSS}^{\tm}$ on the category $\Theta_n\CSS^{\tm}$ with weak equivalences the $P$-local equivalences and cofibrations as in $\Theta_n\CSS^{\tm}_f$.
\end{proposition}

Now, given that we want to consider the one object case, we modify the functors so that the terminal object is the image of $T_0$. Let $\Theta_n\CSS^{\tm}_*$ denote the category of such functors. We can define a model structure analogous to the one in \cref{prop:modelhomotopyalgebras} but for $\Theta_n\CSS^{\tm}_*$
given by localizing with respect to the set $P_*$, which corresponds to the maps $p_n$ with the additional condition that the coproduct $\bigsqcup_{k=1}^i\Hom_{\tm}(T_1,-)$ is taken in the category $\Theta_n\CSS^{\tm}_*$ 

\begin{proposition}\cite[5.7]{BergnerRezkComparisonI}
Consider the category of functors $\tm\to\Theta_n\CSS$ such that the image of $T_0$ is $\Delta[0]$. There is a model category structure ${H\Alg_{\Theta_n\CSS}^{\tm}}_*$
 in which the fibrant objects are homotopy $\tm$-algebras in $\Theta_n\CSS$.    
\end{proposition}

The above model structure has been used to compare the category of homotopy algebras with the category of strict algebras in the following way.

\begin{theorem}\cite[5.8]{BergnerRezkComparisonI}
    There is a Quillen equivalence of model categories
    \[
        F_2\colon {H\Alg_{\Theta_n\CSS}^{\tm}}_*\rightleftarrows \Alg_{\Theta_n\CSS}^{\tm}\colon G_2.
    \]
\end{theorem}

Note that we have seen the following Quillen equivalences in this section
\[
{H\Alg_{\Theta_n\CSS}^{\tm}}_*\rightleftarrows \Alg_{\Theta_n\CSS}^{\tm}\rightleftarrows\Mon(\Theta_n\CSS).
\]
The above equivalence compose since the left adjoint functors are the topmost maps. Hence, we have a single Quillen equivalence
\begin{equation}\label{eq:1st-link}
{H\Alg_{\Theta_n\CSS}^{\tm}}_*\rightleftarrows\Mon(\Theta_n\CSS).
\end{equation}

\section{Comparison of categories}\label{sec:comparison}
Now that we have set ourselves up with the corresponding model structures, we dedicate this section to complete the chain of Quillen equivalences between monoidal $(\infty,n-1)$-categories, using the model of $\Mon(\Theta_{n-1}\CSS)$, and $(\infty,n)$-categories with one object, using the model of $\Theta_n\mathcal{S}e\mathcal{C}at^{0}_*$.

On one hand, we saw in \Cref{sec:monoids} that $\Mon(\Theta_{n-1}\CSS)$ is Quillen equivalent to the model category of homotopy algebras ${H\Alg_{\Theta_{n-1}\CSS}^{\tm}}_*$. The latter category has the following equivalence.

\begin{theorem}{\cite[5.10]{BergnerRezkComparisonI}}
There is a Quillen equivalence of model categories
\[
{H\Alg_{\Theta_{n-1}\CSS}^{\tm}}_*\rightleftarrows\mathcal{S}e\mathcal{C}at(\Theta_{n-1}\CSS)_{*,f}.
\]
\end{theorem}

Note that the Quillen equivalences from the previous theorem and \Cref{prop:sect-inj=proj} compose, hence we have a Quillen equivalence
\begin{equation}\label{eq:2nd-link}
{H\Alg_{\Theta_{n-1}\CSS}^{\tm}}_*\rightleftarrows\mathcal{S}e\mathcal{C}at(\Theta_{n-1}\CSS)_{*,c}.
\end{equation}

Hence, all that is left is to prove that there is a Quillen equivalence between Segal category objects in complete Segal $\Theta_{n-1}$-spaces and Segal $\Theta_n$-monoids.

Thinking of Segal category objects in $\Theta_{n-1}\CSS$ as having objects of the form $\Delta\times\Theta_{n-1}\to\ssets$ is useful when comparing the model structures because there is already a functor that induces a Quillen pair on the injective structures. Namely, we can consider the map $d\colon\Delta\times\Theta_{n-1}\to\Theta_n$ that sends an object $([m],c)$ to the object $[m](c,\dots ,c)$. This functor induces a map of functor categories $d^*\colon \thetanspaces\to(\ssets^{\Theta_{n-1}^{op}})^{\Delta^{op}}$ given by pre-composition with $d$. Using right Kan extensions, we obtain a right adjoint $d_*$ that forms a Quillen pair \cite[3.2]{BergnerRezkComparisonII}. The functor $d^*$ also has a left adjoint denoted $d_\#$, which will only be used in a minor computation in this section.

We want to use the pair $(d^*,d_*)$ to compare our models of Segal $\Theta_n$-monoids and Segal category objects in complete Segal spaces. Let us restrict the functor $d^*$ to the full category of $\Theta_n$-spaces with one object. Note that the object $[0]$ of $\Theta_n$ has preimage under $d$ all the elements of the form $([0],c)$ for $c$ an object of $\Theta_{n-1}$. Hence, if we restrict the functor $d^*$ to the full subcategory $\thetanspaces_*$, the image now becomes $\left(\ssets^{\Theta_{n-1}^{op}}\right)^{\Delta^{op}}_*$, which corresponds to the category of functors $\Delta^{op}\to\ssets^{\Theta_{n-1}^{op}}$ that send the object $[0]$ of $\Delta$ to the discrete simplicial space given by $\{*\}$. We consider then the restricted functor $d^*\colon\thetanspaces_{*,c}\to\left(\ssets^{\Theta_{n-1}^{op}}\right)^{\Delta^{op}}_{*,c}$. Applying right Kan extension to $d^*$ gives us a right adjoint that we denote $d_*\colon \left(\ssets^{\Theta_{n-1}^{op}}\right)^{\Delta^{op}}_{*,c}\to \thetanspaces_{*,c}$.

\begin{proposition}\label{prop:Quillen-pair}
    The adjoint pair
    \[
    d^*\colon\ssets^{\Theta_n^{op}}_{*,c}\rightleftarrows\left(\ssets^{\Theta_{n-1}^{op}}\right)^{\Delta^{op}}_{*,c}\colon d_*
    \]
    is a Quillen pair.
\end{proposition}
\begin{proof}
Note that both cofibrations and weak equivalences are defined levelwise in each model structure. Additionally, since the functor $d^*$ is given by pre-composition, it preserves the spaces at each level. Hence, $d^*$ preserves both cofibrations and acyclic cofibrations.
\end{proof}

We want to show that the above Quillen pair induces a Quillen equivalence after localizing the two model structures with respect to the appropriate Segal and completeness conditions. Let us see first some properties. Recall that the category $\Theta_n\mathcal{S}e\mathcal{C}at^{0}_{*,c}$ is obtained by applying left Bousfield localization to $\ssets^{\Theta_n^{op}}_{*,c}$ with respect to the set of maps 
\[
S= \{V[1](Se)_{*}\cup Cpt_{\Theta_n,\Ocal}\cup Se_{\Theta_n,*}.
\]

We also have that $\mathcal{S}e\mathcal{C}at(\Theta_{n-1}\CSS)_{*,c}$ is obtained by localizing $\left(\ssets^{\Theta_{n-1}^{op}}\right)^{\Delta^{op}}_{*,c}$ with respect to the set of maps $T$ given by the maps
\[
G[m]\times\Theta(\alpha)^t_{\underline{*}}\to\Delta[m]\times\Theta(\alpha)^t_{\underline{*}},
\]
where $m\geq 2$ and $\alpha$ is an object of $\Theta_{n-1}$, union with the set
\[
Rec_{\Delta,*}(S_{\Theta_{n-1}\CSS})= \{\Sigma(s)_{(*,*)}\mid s\in S_{\Theta_{n-1}\CSS}\},
\]
where $S_{\Theta_{n-1}\CSS}$ is the localizing set of maps for complete Segal $\Theta_{n-1}$-spaces and $\Sigma$ is the suspension functor defined by $\Sigma X:=d^*V[1](X)$. 

The following result helps us identify Segal category objects in $\Theta_{n-1}\CSS$ using the localizing set described above.

\begin{proposition}\label{prop:claim3}
    Let $f\colon W\to W'$ be a map between $T$-local objects in $\ssets^{\Delta^{op}\times\Theta_{n-1}^{op}}_{*,c}$. Then $f\in \overline{T}$ iff and only if the functor $f_{([1],c)}\colon W([1],c)\to W'([1],c)$ is a weak equivalence of spaces for all objects $c$ of $\Theta_{n-1}$.
\end{proposition}
\begin{proof}
    Note that the model structure at hand is injective, hence maps between $T$-local objects are in $\overline{T}$ if and only if they are levelwise weak equivalences. We also have that $T$-local objects satisfy the Segal condition in \cref{def:Segal-object}, so the value of a general $([m],c)$ in $\Delta\times\Theta_{n-1}$ is given by a homotopy limit of values at $([1],c)$ and $([0],c)$. The result follows after considering that in our specific case the image of $([0],c)$ is just a point for all $c$. 
\end{proof}

The goal of this section is to prove that the Quillen pair from \cref{prop:Quillen-pair} induces a Quillen equivalence after localizing the left category with respect to $S$ and the right category with respect to $T$. This result is a modification of \cite[6.4]{BergnerRezkComparisonII} and hence the strategy that we follow is a modification of the strategy used in the proof of said theorem. Let us first explore some properties on the Quillen pair $(d^*,d_*)$.

\begin{proposition}\label{prop:claim1}
    The functor $d_*$ takes $T$-local objects to $S$-local objects.
\end{proposition}
\begin{proof}
    Let $W$ be a $T$-local object, meaning a Segal category object in $\Theta_{n-1}\CSS$. We want to show that $d_*W$ is $S$-local, that means, that is injective fibrant such that the induced map in the homotopy mapping spaces is a weak equivalence for every element of $S$. Note that since $d_*$ is the right adjoint of a Quillen pair, $d_*W$ must be injective fibrant.

    Let us recall that $\Map_{\thetanspaces_*}(Y,d_*W)\cong\Map_{\ssets^{\Delta^{op}\times\Theta_{n-1}^{op}}_*}(d^*Y,W)$. Thus, to prove that the induced map is a weak equivalence is equivalent to proving that the induced map for $W$ is a weak equivalence for all maps in the set $d^*S$, so it suffices to show that $d^*S\subseteq \overline{T}$.

    To see that the first two subsets in the union of $S$ are in $\overline{T}$, we note that both subsets have elements of the form $V[1](s)_{(*,*)}$ where $s\in S'$ is a generating map for complete Segal $\Theta{n-1}$-spaces. By definition of the suspension, after applying $d^*$ these maps correspond to the subset $\{\Sigma(s)_{(*,*)}\}$ of $T$ which in turn is a subset of $\overline{T}$.

    For the subset $Se_{\Theta_n,*}$, we note that our maps are modifications of the maps of $Se^\Theta$ from \cite[4.3]{BergnerRezkComparisonII}. Additionally, in the proof of \cite[6.1]{BergnerRezkComparisonII} it is shown that the maps in $d^*Se^\Theta$ are weakly equivalent to homotopy pushouts of maps in $Se^{\Delta}$. Modifying the proof of this fact one can see that the maps in $d^*Se_{\Theta_n,*}$ are weakly equivalent to homotopy pushouts of maps in $Se_{\Delta,*}$ and therefore $d^*Se_{\Theta_n,*}\subseteq \overline{T}$.    
\end{proof} 

We can also ask whether the functor $d^*$ takes $S$-local objects to $T$-local objects. The following result shows that a restriction of the statement holds when we relax the condition of being fibrant.

\begin{proposition}\label{prop:claim2}
    Let $Y$ be an $S$-local object of $\thetanspaces_{*,c}$. Then $d^*Y$ is such that for every map $s\colon A\to B$ in $T$, the induced map $s^*\colon\Map^h(B,d^*Y)\to\Map^h(B,d^*Y)$ is a weak equivalence.
\end{proposition}
\begin{proof}
    Let $Y$ be an object of $\thetanspaces_{*,c}$ that induces weak equivalences. Since $d^*$ preserves levelwise weak equivalences, we can additionally assume $Y$ is injective fibrant. In other words, assume $Y$ is $S$-local.

    Let us consider an injective fibrant replacement $f\colon d^*Y\to \textbf{L}_Td^*Y$ of $d^*Y$ in $\mathcal{S}e\mathcal{C}at(\Theta_{n-1}\CSS)_{*,c}$ and let us verify that  the replacement is a Segal category object in $\Theta_{n-1}\CSS$. Using \cite[5.1]{BergnerRezkComparisonII}, we must check that $\textbf{L}_Td^*Y$ satisfies conditions (b) and (c). Note that for all objects $c$ of $\Theta_{n-1}$, since $Y[0]=\{*\}$, we have that
    \[
    \textbf{L}_Td^*Y([m],c)\simeq d^*Y([m],c)=Y[m](c,\dots,c),
    \]
    and
    \[
    \textbf{L}_Td^*Y([1],c)\times\dots\times\textbf{L}_Td^*Y([1],c)\simeq Y[1](c)\times^h
    \cdots\times^hY[1](c).
    \]

    Since $Y$ is $Se_{\Theta_n,*}$-fibrant, condition (b) holds. For condition (c), we note that since $Y[0]=\{*\}$, there is only one simplicial space map $\map_{\textbf{L}_Td^*Y}=\textbf{L}_Td^*Y([1],-)$ which is a complete Segal space by construction.
\end{proof}

Lastly, we include a result that consider the behavior of the derived adjuntion unit of the pair in \cref{prop:Quillen-pair}.

\begin{proposition}\label{prop:claim4}
    Let $Y$ be any object of $\thetanspaces_{*,c}$. Then the map
    \[
    Y[1](c)\to d_*\textbf{L}d^*Y[1](c)
    \]
    is a weak equivalence of spaces, where $\textbf{L}$ is an injective fibrant replacement functor.
\end{proposition}
\begin{proof}
   Recall that
    \begin{align*}
        Y[1](c)&\cong\Map(\Theta[1](c),Y)\\
        &\cong \Map(\Theta[1](c),d_*d^*Y)\\
        &\cong \Map(d^*\theta[1](c),d^*Y)\\
        &\cong\Map(\Sigma\Theta( c)^t,d^*Y),
    \end{align*}
    and
    \begin{align*}
        d_*\textbf{L}d^*Y[1](c)&\cong\Map(\Theta[1](c),d_*\textbf{L}d^*Y)\\
        &\cong \Map(d^*\Theta[1](c),\textbf{L}d^*Y)\\
        &\cong\Map(\Sigma\Theta(c)^t,\textbf{L}d^*Y).
    \end{align*}

    Hence the map $Y[1](c)\to d_*\textbf{L}d^*Y[1](c)$ is isomorphic to the map
    \[
    \Map(\Sigma\Theta(c)^t,d^*Y)\to\Map(\Sigma\Theta(c)^t,\textbf{L}d^*Y).
    \]
    As seen in the proof of \cite[6.5]{BergnerRezkComparisonII}, the above map can be obtained by taking pullbacks of the rows of the diagram
    \[
    \begin{tikzcd}
        (d^*Y)([1],c)\ar[r]\ar[d,"\simeq"']&(d^*Y)([0],c)^{\times 2}\ar[d,"\simeq"']& (d^*Y)([0],[0])^{\times 2}\ar[l]\ar[d,"\simeq"']\\
        (\textbf{L}d^*Y)([1],c)\ar[r]&(\textbf{L}d^*Y)([0],c)^{\times 2}& (\textbf{L}d^*Y)([0],[0])^{\times 2}.\ar[l]
    \end{tikzcd}
    \]
    In our case, the right hand side square is made of discrete simplicial sets of one object and all the maps are identities. Furthermore, the left bottom horizontal map is a fibration since $\textbf{L}d^*Y$ is injective fibrant. Since the vertical maps are weak equivalences of spaces, the desired map must be a weak equivalence.
\end{proof}

To finish our work, we consider the following theorem, which is a modified version of \cite[6.4]{BergnerRezkComparisonII}.

\begin{theorem}\label{thm:missing-link}
There is a Quillen equivalence of model categories
\[
d^*\colon\Theta_n\mathcal{S}e\mathcal{C}at^{0}_{*,c}\rightleftarrows \mathcal{S}e\mathcal{C}at(\Theta_{n-1}\CSS)_{*,c}\colon d_*.
\]
\end{theorem}
\begin{proof}
Since the two model structures involved are localizations of injective model structures, we have that all the objects are cofibrant. Hence, proving that the pair $(d^*,d_*)$ is a Quillen equivalence is equivalent to proving the following two conditions:
\begin{enumerate}
    \item[(a)] for all $T$-local objects $W$ of $\ssets^{\Delta^{op}\times\Theta_{n-1}^{op}}_*$, the map $d^*d_*W\to W$ is in $\overline{T}$; and
    \item[(b)] for all objects $Y$ of $\thetanspaces_{*,c}$, the composite $Y\to d_*d^*T\to d_*\textbf{L}_Td^*Y$ is in $\overline{S}$.
\end{enumerate}
To prove the first condition, let $W$ be a $T$-local object. By \cref{prop:claim1} and \cref{prop:claim2}, the map $d^*d_* W\to W$ is a map between $T$-local objects. Hence, by \cref{prop:claim3}, it is sufficient to prove that the map
\[
d^*d_* W([1],c)\to W([1],c)
\]
is a weak equivalence of spaces. Note that
\[
\begin{array}{rl}
    d^*d_*W([1],) \cong &\Map(\Delta[1]\times\Theta(c),d^*d_*W)\\
     \cong & \Map(d_\#(\Delta[1]\times\Theta(c)),d_*W)\\
     \cong & \Map(\Theta[1](c),d_*W)\\
     \cong & \Map(d^*(\Theta[1](c)),W)\\
     \cong & \Map(\Sigma\Theta(c)^t,W).
\end{array}
\]

Since $\Sigma(\Theta(c)^t)$ is defined via a pushout, we can identify the desired map with a homotopy pullback of a weak equivalence of spaces, as seen in the proof of \cite[6.4]{BergnerRezkComparisonII}, and therefore is a weak equivalence itself.

To prove the second condition, just as for \cite[6.4]{BergnerRezkComparisonII}, we consider the commutative square
\[
\begin{tikzcd}
    Y\ar[r]\ar[d]& d_*\textbf{L}_Td^*Y\ar[d]\\
    \textbf{L}_SY\ar[r]&d_*\textbf{L}_Td^*\textbf{L}_SY
\end{tikzcd}
\]
where the vertical arrows are in $\overline{S}$. Hence to show that the top horizontal arrow is in $\overline{S}$, it is enough to show that the bottom horizontal arrow is. We know by \cref{prop:claim2} that $d^*$ takes $S$-local objects to $T$-local objects, so we can simply replace $\textbf{L}_T$ by an injective fibrant replacement functor $\textbf{L}$. The resulting object in the lower right corner is itself $S$-fibrant by \cref{prop:claim1}. Hence by \cref{prop:claim3} and \cref{prop:claim4} we have the desired result.
\end{proof}
Lastly, we note that the Quillen equivalence from the previous theorem composes with the Quillen equivalence from \cref{thm:inj=proj-Segal-thetan-monoids}. Hence, we have a Quillen equivalence
\begin{equation}\label{eq:3rd-link}
\Theta_n\mathcal{S}e\mathcal{C}at^{0}_{*,f}\rightleftarrows \mathcal{S}e\mathcal{C}at(\Theta_{n-1}\CSS)_{*,c}
\end{equation}
Putting everything together, we have the following chain of Quillen equivalences where the top arrow represents the left adjoint
\begin{center}
    \begin{tikzcd}
        \Mon(\Theta_{n-1}\CSS)\arrow[r, shift right=0.5ex]&
        {H\Alg_{\Theta_{n-1}\CSS}^{\tm}}_*\ar[l,"\ref{eq:1st-link}"',shift right=0.5ex]\ar[r,"\ref{eq:2nd-link}", shift left=0.5ex]&
        \mathcal{S}e\mathcal{C}at(\Theta_{n-1}\CSS)_{*,c}\ar[r,shift right=0.5ex]\ar[l, shift left=0.5ex]&
        
        \Theta_n\mathcal{S}e\mathcal{C}at^{0}_{*,f}.\ar[l,shift right=0.5ex,"\ref{eq:3rd-link}"']
        
    \end{tikzcd}
\end{center}


\bibliographystyle{amsalpha}
\bibliography{bibliography.bib}

\end{document}